\documentclass[11pt,a4paper]{article}
\usepackage[T1]{fontenc}
\usepackage{lmodern,amsmath,amssymb,amsthm}
\usepackage[margin=28mm]{geometry}
\usepackage[hidelinks]{hyperref}
\allowdisplaybreaks[2]
\newtheorem{theorem}{Theorem}[section]
\newtheorem{lemma}[theorem]{Lemma}
\newtheorem{proposition}[theorem]{Proposition}
\newtheorem{corollary}[theorem]{Corollary}
\theoremstyle{remark}
\numberwithin{equation}{section}
\newcommand{\lp}{\ell_p^n}
\newcommand{\ph}{\varphi}
\newcommand{\norm}[2]{\|#1\|_{#2}}
\newcommand{\R}{\mathbb R}
\newcommand{\lpi}{\ell_p^{n,\circ}}
\title{Approximation by Bernstein operators in\\
discrete and integral $L_p$ metrics}

\author{Yurii Kolomoitsev%
\thanks{This work was supported by the German Research Foundation
(DFG) under grant KO 5804/3-1.}\\[2mm]
\small Institute for Numerical and Applied Mathematics\\
\small Georg-August University of G\"ottingen\\
\small Lotzestrasse 16--18, 37083 G\"ottingen, Germany\\
\small \texttt{kolomoitsev@math.uni-goettingen.de}}

\date{}

\begin{document}
\maketitle

\begin{abstract}
We study approximation by the classical Bernstein
operators in the integral and discrete metrics for
$1\le p<\infty$. In particular, we develop a theory
of strong converse inequalities in the discrete
and mixed metrics and obtain two-sided error estimates
in terms of discrete and semi-discrete measures of
smoothness involving the Ditzian--Totik modulus of
smoothness, as well as in terms of $K$-functionals.
On the basis of these results, we investigate the
relationship between the errors in the discrete
and integral metrics and extend the classical
characterization of approximation rates to the
range $1/(2p)<\alpha\le 1$. We also show that
the lower bound $1/(2p)$ is sharp.
Furthermore, we characterize the saturation class
of the Bernstein operators in $L_1[0,1]$, thereby
giving an affirmative answer to a conjecture of
K.\,G.~Ivanov. We also establish several negative
results concerning error characterizations in the
integral metric, some of which apply to general
sampling operators.
\end{abstract}

\begin{quote}

\medskip

\end{quote}

\section{Introduction}

The classical Bernstein operators
\[
 B_nf(x)=\sum_{k=0}^n f(k/n)\binom nk x^k(1-x)^{n-k},
 \qquad x\in[0,1],
\]
are among the most fundamental objects in approximation theory.
Due to their remarkable properties and numerous
applications in various areas of mathematics, they
have been the subject of extensive research for more
than a century (see, e.g., the monographs
\cite{Lorentz,Bustamante} and Chapter~10
of \cite{DL}).

A major advance in the study of the approximation
properties of Bernstein operators was the establishment
of the strong converse inequality  by
Totik \cite{Totik} and Knoop and Zhou \cite{KZ},
which, together with the corresponding direct estimate,
yields
\begin{equation*}
 \norm{f-B_nf}{\infty}
 \asymp\omega_2^\ph(f,n^{-1/2})_\infty,
 \qquad f\in C[0,1],
\end{equation*}
where $\omega_2^\ph$ is the Ditzian--Totik modulus
of smoothness with the weight $\ph(x)=\sqrt{x(1-x)}$. For a general treatment of strong converse inequalities,
we refer to Ditzian and Ivanov \cite{DI93}.

In contrast to the uniform metric, the study of
approximation by Bernstein operators in $L_p[0,1]$,
$1\le p<\infty$, is complicated by the fact that
these operators depend on point values of $f$
and are not bounded with respect to the $L_p$-norm.

One way to overcome this difficulty is to replace the
point values of $f$ in the definition of $B_n$ by local
integral averages. This leads to the so-called
Bernstein--Kantorovich operators, which are uniformly
bounded in $L_p[0,1]$ for $1\le p<\infty$.
The approximation properties of these operators in
$L_p$ are now well understood
(see, e.g., \cite{Totik83p,Totik83L1,DT,Ditzian2007}).
For example, Gonska and Zhou \cite{GZ} established
strong converse inequalities in terms of a $K$-functional
associated with the differential operator
$g\mapsto(\ph^2g')'$.

Another approach to approximation in the integral metric
is to retain the classical Bernstein operators and to
use measures of smoothness that take into account
the pointwise behavior of functions.
In this direction, Andreev and Popov \cite{AP83}
established the direct estimate
\[
 \norm{f-B_nf}{p}\lesssim\tau_2(f,n^{-1/2})_p,
 \qquad f\in C[0,1],\quad 1\le p<\infty,
\]
where $\tau_2$ is the averaged modulus of smoothness
(see also \cite[Theorem~4.1, p.~73]{SP}).
Taking into account the better approximation properties
of Bernstein polynomials near the endpoints of the
interval, Ivanov \cite{Iv84} refined this estimate
by introducing a weighted averaged modulus of smoothness.
For further results on direct estimates and their
sharpness, we refer to van Wickeren \cite{Wickeren88},
who also established direct and inverse theorems
in stronger metrics involving local suprema
\cite{Wickeren89}.

For approximation in the standard $L_p$-metric,
Ivanov \cite{Iv86} proved that for $f\in C[0,1]$,
$1<p<\infty$, and $1/p<\alpha<1$,
\begin{equation}\label{intro-ivanov}
 \norm{f-B_nf}{p}=O(n^{-\alpha})
 \quad\Longleftrightarrow\quad
 \omega_2^\ph(f,t)_p=O(t^{2\alpha}).
\end{equation}
He also characterized the saturation class of
Bernstein operators for $1<p<\infty$ and posed a
conjecture concerning saturation in $L_1[0,1]$
\cite[p.~379]{Iv86} (see also
\cite[Problem~10.8, p.~398]{Bustamante}).

However, while Ivanov's results characterize the asymptotic
behavior of the approximation error, the problem of
obtaining two-sided estimates of $\norm{f-B_nf}{p}$
for a fixed $n$ is of a different nature. It is clear that, due to the dependence of $B_nf$
on point values of $f$, the approximation error
$\norm{f-B_nf}{p}$ cannot be characterized, even
for continuous functions, by a measure of smoothness
that is continuous with respect to the $L_p$-norm.
In fact, as we show in Section~\ref{obstructions},
such a characterization uniformly in $n$ is impossible
even without the continuity assumption if the measure
of smoothness is quasi-monotone in its scale parameter.

The situation changes if one considers approximation
in the discrete metric determined by the sampling nodes
or simultaneously in the integral and discrete metrics.
In this setting, it is natural to use measures of
smoothness that incorporate information on the values
of the function at the sampling nodes.

In this regard, it is worth noting that the use of
discrete information in the construction of measures
of smoothness has a long history.
Ragozin \cite{Ragozin} introduced a discrete analogue
of the Peetre $K$-functional in connection with spline
smoothing, while Ditzian \cite{D87} and, subsequently,
Ditzian and Prymak \cite{DP14} studied the determination
of smoothness properties of functions from discrete data.
In the context of approximation by sampling operators,
Buhmann and Dai \cite[Theorem~6.3]{BD} obtained a
realization of a discrete $K$-functional in terms
of quasi-interpolation operators based on radial
basis functions.

For approximation by sampling operators in $L_p$,
it is also natural to consider measures of
smoothness that combine integral and discrete norms.
Such semi-discrete measures of smoothness were
introduced in \cite{KL} and further developed
in various settings
(see \cite{K26JMAA,K26,CL26,ACK26}).
For example, two-sided estimates of the sum of the
integral and discrete approximation errors for a wide
class of sampling operators were obtained in \cite{K26}.
For the classical Bernstein operators, Costarelli
and Lavella \cite[Theorem~6.4]{CL26} established
a direct estimate in terms of a semi-discrete
modulus of smoothness involving the ordinary modulus
of smoothness of second order.

The aim of this paper is to develop a theory of
strong converse inequalities for the classical
Bernstein operators in the discrete and mixed metrics
and to investigate its implications for approximation
in the integral metric.

We begin with approximation in the discrete metric
and establish, for $1\le p<\infty$, the following strong
converse inequality
\begin{equation*}
 \frac1n\norm{\ph^2(B_nf)''}{p}
 \lesssim \norm{f-B_nf}{\lp},
\end{equation*}
where $\norm{\cdot}{\lp}$ denotes the discrete
$L_p$-norm associated with the Bernstein nodes.
This inequality plays a central role in our study
and enables us to characterize the discrete
approximation error in terms of both discrete
$K$-functionals and the classical Ditzian--Totik
modulus of smoothness. In particular, we show that
\[
 \norm{f-B_nf}{\lp}
 \asymp \omega_2^\ph(I_nf,n^{-1/2})_p,
\]
where $I_nf$ is the piecewise linear interpolant of $f$
at the Bernstein nodes.

We then turn to approximation in the mixed metric
and establish the equivalence
\begin{equation}\label{intro-mixed}
 \norm{f-B_nf}{p}+\norm{f-B_nf}{\lp}
 \asymp
 \omega_2^\ph(f,n^{-1/2})_p
 +n\int_0^{1/(2n)}
 \norm{\widetilde\Delta_t^2 f}{\lp}\,dt,
\end{equation}
where $\widetilde\Delta_t^2$ denotes the second-order
difference with a suitable modification at the endpoints
of $[0,1]$.
An important feature of this characterization is that
the two terms on the right-hand side of
\eqref{intro-mixed} involve different scales:
the approximation scale $n^{-1/2}$ and the
sampling scale $n^{-1}$. We also obtain several equivalent forms of
\eqref{intro-mixed} involving local integral averages,
piecewise linear interpolation, and a semi-discrete
$K$-functional, which admits a realization by the
Bernstein polynomials themselves.

Having established the above characterizations, we
investigate the relationship between the approximation
errors in the discrete and integral metrics.
Although these errors are not comparable in general,
we show that the discrete approximation error can be
estimated in terms of the sum of the integral
approximation error and an additional measure of smoothness.
Moreover, if the integral approximation errors decay
sufficiently fast, the discrete approximation error
can be controlled solely in terms of the integral
approximation errors at different scales.
As a consequence, we extend the characterization
\eqref{intro-ivanov} to the range
$1\le p<\infty$ and $1/(2p)<\alpha\le 1$
and show that, in this range, the integral and mixed
approximation errors have the same rates of decay.
We also show that the lower bound $1/(2p)$ on
$\alpha$ is sharp.

Furthermore, we characterize the saturation class of
the classical Bernstein operators in $L_1[0,1]$
by showing that for $f\in C[0,1]$,
\[
 \norm{f-B_nf}{1}=O(n^{-1})
 \quad\Longleftrightarrow\quad
 f\in AC[0,1],\quad \ph^2f'\in BV[0,1],
\]
thereby giving an affirmative answer to the conjecture
of Ivanov \cite[p.~379]{Iv86} (see also
\cite[Problem~10.8, p.~398]{Bustamante}).

Finally, we establish several negative results
concerning approximation in the integral metric.
Some of these results are not specific to Bernstein
operators but apply to general sampling operators.
In particular, we show that the approximation errors
of two distinct sampling operators cannot be
uniformly compared in the $L_p$-norm, even if the
operators are based on the same sampling nodes.

The paper is organized as follows.
In Section~2, we introduce the notation used
throughout the paper.
In Section~3, we present strong converse inequalities
and characterizations of the approximation errors
in the discrete and mixed metrics.
Section~4 is devoted to the comparison of approximation
errors in different metrics, approximation rates,
and saturation.
In Section~5, we discuss the limitations of error
characterizations in the integral metric.
Auxiliary results are collected in Section~6,
while the proofs of the main results are given
in Section~7.
For the reader's convenience, some classical identities
and estimates are collected in the Appendix.

\section{Notation}

All functions are assumed to be real-valued. Throughout the paper, $1\le p<\infty$, $n\in\mathbb N$, $h=1/n$, and
\[
 X_n=\{k/n:k=0,\ldots,n\}.
\]
For any function $f$ defined on $X_n$, write $f_k=f(k/n)$ and put
\[
 \norm f{\lp}:=\left(\frac1{n+1}\sum_{k=0}^n|f_k|^p\right)^{1/p}.
\]
We denote the $L_p[0,1]$-norm by $\|\cdot\|_p$ and the space of algebraic polynomials of degree at most $m$ by $\mathcal P_m$. Whenever sampling is involved, we assume that
$f\in L_p[0,1]$ has prescribed finite values
at the sampling nodes. We write
\[
 p_{n,k}(x)=\binom nk x^k(1-x)^{n-k},\qquad k=0,\ldots,n,
\]
so that
\[
 B_nf(x)=\sum_{k=0}^nf_kp_{n,k}(x).
\]
We put $p_{n,k}=0$ for indices outside $\{0,\ldots,n\}$
and write $\ph_k=\ph(k/n)$, $0\le k\le n$.
The continuous piecewise linear interpolant of $f$
on $X_n$ is denoted by $I_nf$.

The centered second difference is defined by
\[
 \Delta_t^2f(x)=f(x+t)-2f(x)+f(x-t)
\]
if all its arguments belong to $[0,1]$, and is zero otherwise. For nodal data, in particular,
\[
 (\Delta_{j/n}^2f)_k=f_{k+j}-2f_k+f_{k-j},\qquad j\le k\le n-j.
\]
We define the ordinary and Ditzian--Totik moduli
of smoothness of second order by
\[
 \omega_2(f,\delta)_p=\sup_{0<t\le\delta}\norm{\Delta_t^2f}{p}
 \quad\text{and}\quad
 \omega_2^\ph(f,\delta)_p=\sup_{0<t\le\delta}
 \norm{\Delta_{t\ph(\cdot)}^2f}{p}.
\]

Unless stated otherwise, $C$ denotes a positive
constant, not necessarily the same at each occurrence,
independent of the functions under consideration
and of the essential parameters such as $n$, $h$,
$t$, and $\delta$.
We write $A\lesssim B$ if $A\le CB$ and
$A\asymp B$ if $A\lesssim B$ and $B\lesssim A$.

\section{Strong converse inequalities and error characterizations}
\subsection{Approximation in the discrete metric}

We begin with a characterization of the error of approximation
by Bernstein operators in the discrete metric in terms of
the Ditzian--Totik modulus of smoothness of the piecewise
linear interpolant of $f$.

\begin{theorem}\label{discmod}
For any function $f$ on $X_n$,
\begin{equation}\label{discrete}
 \norm{f-B_nf}{\lp}
 \asymp\omega_2^\ph(I_nf,n^{-1/2})_p.
\end{equation}
\end{theorem}

The following strong converse inequality plays a central role
in our study of approximation by Bernstein operators in both
the discrete and integral metrics.

\begin{theorem}\label{scitheorem}
For any function $f$ on $X_n$,
\begin{equation}\label{sci}
 \frac1n\norm{\ph^2(B_nf)''}{p}\le C\norm{f-B_nf}{\lp}.
\end{equation}
\end{theorem}

Note that the left-hand side of \eqref{sci} involves
the integral norm, whereas the right-hand side depends
only on the error at the sampling nodes.

We next characterize the error of approximation in terms
of a discrete $K$-functional involving weighted second-order
differences.

\begin{theorem}\label{disck}
For any function $f$ on $X_n$,
\begin{equation}\label{dk}
 \norm{f-B_nf}{\lp}\asymp
 \inf_{g:X_n\to\R}\left\{\norm{f-g}{\lp}+n\norm{\ph^2\Delta_{1/n}^2g}{\lp}\right\}.
\end{equation}
Moreover, the equation
\begin{equation}\label{resolvent}
 g-n\ph^2\Delta_{1/n}^2g=f\quad\text{on }X_n,
\end{equation}
has a unique solution $g$, and for this solution
\begin{equation}\label{dk-realization}
 \norm{f-B_nf}{\lp}\asymp\norm{f-g}{\lp}+n\norm{\ph^2\Delta_{1/n}^2g}{\lp}.
\end{equation}
\end{theorem}

In contrast to the discrete $K$-functional in \eqref{dk},
the following characterization involves the integral norm
of the weighted second derivative.

\begin{corollary}\label{nodalk}
For any function $f$ on $X_n$,
\begin{equation}\label{ck}
 \norm{f-B_nf}{\lp}\asymp
 \inf_{g\in C^2[0,1]}
 \left\{\norm{f-g}{\lp}
 +n^{-1}\norm{\ph^2g''}{p}\right\}.
\end{equation}
Moreover, the infimum in \eqref{ck} can be
restricted to $g\in\mathcal P_n$ and is realized,
up to a constant, by $g=B_nf$.
\end{corollary}

The above results also establish a close connection between
discrete and classical measures of smoothness. Indeed,
it follows from \eqref{discrete}, \eqref{dk}, and \eqref{ck}
that both $K$-functionals are equivalent to the Ditzian--Totik
modulus of smoothness $\omega_2^\ph(I_nf,n^{-1/2})_p$.

\subsection{Approximation in the mixed metric}

We now turn to approximation in the mixed metric, where
the error of approximation is measured in both the integral
and discrete norms. In this case, the Ditzian--Totik modulus
of smoothness is supplemented by a semi-discrete measure
of smoothness involving second-order differences at the
sampling nodes. To take into account the endpoints,
for $x\in X_n$ and $0<t\le1/(2n)$ we define
this difference by
\[
 \widetilde\Delta_t^2 f(x)=\begin{cases}
 f(2t)-2f(t)+f(0),&x=0,\\
 \Delta_t^2f(x),&0<x<1,\\
 f(1-2t)-2f(1-t)+f(1),&x=1.
 \end{cases}
\]
\begin{theorem}\label{mixedtheorem}
For any $f\in L_p[0,1]$,
\begin{equation}\label{semi}
\begin{aligned}
 &\norm{f-B_nf}{p}+\norm{f-B_nf}{\lp}\asymp\omega_2^\ph(f,\sqrt h)_p
 +\frac1h\int_0^{h/2}\norm{\widetilde\Delta_t^2f}{\lp}\,dt.
\end{aligned}
\end{equation}
\end{theorem}

As in the case of approximation in the discrete metric,
we also obtain a characterization in terms of a
$K$-functional, which can be realized by the Bernstein
polynomial $B_nf$ itself.

\begin{theorem}\label{mixedk}
For any $f\in L_p[0,1]$,
\begin{equation}\label{kmix}
\begin{aligned}
 &\norm{f-B_nf}{p}+\norm{f-B_nf}{\lp}\asymp\inf_{g\in C^2[0,1]}\Bigl\{\norm{f-g}{p}
 +\norm{f-g}{\lp}+n^{-1}\norm{\ph^2g''}{p}\Bigr\}.
\end{aligned}
\end{equation}
Moreover, the infimum in \eqref{kmix} can be restricted to
$g\in\mathcal P_n$ and is realized, up to a constant, by $g=B_nf$.
\end{theorem}

In particular, Theorems~\ref{mixedtheorem} and \ref{mixedk}
provide a characterization of the $K$-functional in
\eqref{kmix} in terms of a combination of the Ditzian--Totik
modulus of smoothness and a semi-discrete measure of
smoothness based on ordinary second-order differences.

The characterization \eqref{semi} admits several
alternative forms that are useful in applications.
One of them is based on local averages of $f$,
with a suitable modification at the endpoints
to ensure the reproduction of linear functions.
For $h=1/n$, define $A_h f$ on $X_n$ by
\[
 (A_hf)_k=\frac1h
 \begin{cases}
 \displaystyle\int_0^{h/2}
 (3f(s)-f(s+h/2))\,ds, & k=0,\\[2mm]
 \displaystyle\int_{(k-1/2)h}^{(k+1/2)h}
 f(s)\,ds, & 1\le k\le n-1,\\[2mm]
 \displaystyle\int_0^{h/2}
 (3f(1-s)-f(1-s-h/2))\,ds, & k=n.
 \end{cases}
\]

Using these local averages and the piecewise linear
interpolant $I_nf$, we obtain the following equivalent
characterizations of the error in the mixed metric.

\begin{corollary}\label{mixedforms}
For any $f\in L_p[0,1]$ and $1\le q\le p$,
\begin{align}
 \norm{f-B_nf}{p}+\norm{f-B_nf}{\lp}
 &\asymp\omega_2^\ph(f,\sqrt h)_p
 +\norm{f-A_hf}{\lp}\label{forms}\\
 &\asymp\omega_2^\ph(f,\sqrt h)_p
 +\norm{f-I_nf}{p}\label{interpcont}\\
 &\asymp\omega_2^\ph(f,\sqrt h)_p
 +\left(\frac1h\int_0^{h/2}
 \norm{\widetilde\Delta_t^2f}{\lp}^q\,dt\right)^{1/q}.
 \label{semiq}
\end{align}
\end{corollary}
By subadditivity of the modulus of smoothness
and \eqref{dtbounded}, we may replace
$\omega_2^\ph(f,\sqrt h)_p$ in \eqref{interpcont} by
$\omega_2^\ph(I_nf,\sqrt h)_p$.

\section{Error comparison, approximation rates, and saturation}
\label{approxrates}
\subsection{Comparison of discrete and integral errors}
We first compare the discrete and integral approximation
errors for a fixed $n$. To this end, we introduce
a semi-discrete measure of smoothness involving
only the interior nodes. For $f\in L_p[0,1]$, we put
\[
 R_n(f)_p=\left(\sum_{k=1}^{n-1}
 \int_0^{h/2}|(\Delta_t^2f)_k|^p\,dt\right)^{1/p}.
\]
For $n=1$, we set $R_1(f)_p=0$.

\begin{theorem}\label{comparison}
For $f\in L_p[0,1]$,
\begin{equation}\label{compareequiv}
 \norm{f-B_nf}{p}+\norm{f-B_nf}{\lp}\asymp\norm{f-B_nf}{p}+R_n(f)_p.
\end{equation}
\end{theorem}

Estimating $R_n(f)_p$ in terms of the ordinary
and Ditzian--Totik moduli of smoothness, we obtain
the following consequences of Theorem~\ref{comparison}.

\begin{corollary}\label{ordinary}
For $f\in C[0,1]$,
\begin{align}
 \norm{f-B_nf}{\lp}
 &\le C\left(\norm{f-B_nf}{p}
 +h^{1/p}\int_0^h
 \frac{\omega_2(f,t)_p}{t^{1+1/p}}\,dt\right)
 \label{ordinaryineq}
\end{align}
and
\begin{equation}\label{weightedineq}
 \norm{f-B_nf}{\lp}
 \le C\left(\norm{f-B_nf}{p}
 +h^{1/(2p)}\int_0^{\sqrt h}
 \frac{\omega_2^\ph(f,t)_p}{t^{1+1/p}}\,dt\right).
\end{equation}
\end{corollary}

Note that the integral terms in \eqref{ordinaryineq}
and \eqref{weightedineq} are, in general, not comparable.
Thus, these two estimates complement each other.

While the preceding estimates involve additional measures
of smoothness, the following theorem shows that the discrete
approximation error can be controlled solely in terms of
the integral approximation errors, provided that the latter
decay sufficiently fast.
\begin{theorem}\label{multiscale}
Let $f\in C[0,1]$ and $\alpha>1/(2p)$. Then
\begin{equation}\label{multiscaleineq}
 \norm{f-B_nf}{\lp}\le C\sup_{j\ge0}2^{j\alpha}\norm{f-B_{2^jn}f}{p},
\end{equation}
where $C$ depends only on $p$ and $\alpha$.
\end{theorem}

\subsection{Approximation rates and saturation}

The results of the preceding subsections allow us to
obtain a sharp characterization of the rates of
approximation by Bernstein operators in the integral
metric in terms of the Ditzian--Totik modulus of
smoothness.

\begin{corollary}\label{rates}
Let $f\in C[0,1]$ and $1/(2p)<\alpha\le1$. Then
\begin{equation}\label{ratechain}
\begin{aligned}
 \norm{f-B_nf}{p}=O(n^{-\alpha})
 &\iff\norm{f-B_nf}{p}+\norm{f-B_nf}{\lp}
 =O(n^{-\alpha})\\
 &\iff\omega_2^\ph(f,t)_p=O(t^{2\alpha}).
\end{aligned}
\end{equation}
If, in addition, $\alpha<1$, these conditions are equivalent
to $E_n(f)_p=O(n^{-2\alpha})$, where
$E_n(f)_p=\inf_{P\in\mathcal P_n}\norm{f-P}{p}$.
All the equivalences remain valid with $O$ replaced by $o$.
\end{corollary}

For $1<p<\infty$ and $1/p<\alpha<1$, the equivalence
of the first and last conditions in \eqref{ratechain}
with $O$ follows from a result of Ivanov
\cite[Corollary~2, p.~379]{Iv86}.
Corollary~\ref{rates} extends this result to the range
$1/(2p)<\alpha\le1$ and also covers the case $p=1$.

The following proposition shows that the restriction
$\alpha>1/(2p)$ in Corollary~\ref{rates} is sharp,
even if the condition on the modulus of smoothness
is formulated with $o$ instead of $O$.

\begin{proposition}\label{sharpness}
Let $1\le p<\infty$.

\noindent\textup{(i)}
There exists a function $f\in C[0,1]$ such that
\[
 \norm{f-B_nf}p=o(n^{-1/(2p)}),\qquad
 \omega_2^\ph(f,t)_p=o(t^{1/p}),
\]
but for every $\alpha>0$,
\begin{equation}\label{sharpness1}
 \limsup_{n\to\infty}
 n^\alpha\norm{f-B_nf}{\lp}=\infty.
\end{equation}

\noindent\textup{(ii)}
There exists a function $f\in C[0,1]$ such that
\[
 \omega_2^\ph(f,t)_p=o(t^{1/p}),
\]
but for every $\alpha>0$,
\begin{equation*}
 \limsup_{n\to\infty}
 n^\alpha\norm{f-B_nf}p=\infty.
\end{equation*}
\end{proposition}

Thus, at the critical value $\alpha=1/(2p)$,
neither the integral approximation error nor the
Ditzian--Totik modulus of smoothness guarantees
any positive power rate of approximation in the
discrete metric. Moreover, the latter modulus
does not guarantee such a rate even in the integral metric.

As a further consequence of Corollary~\ref{rates},
we obtain an affirmative answer to the conjecture
of Ivanov \cite[p.~379]{Iv86} concerning the saturation
of Bernstein operators in $L_1[0,1]$.
The problem of determining the saturation class was
also posed by Bustamante
\cite[Problem~10.8, p.~398]{Bustamante}.

\begin{theorem}\label{saturation}
For $f\in C[0,1]$, the following conditions are equivalent:
\begin{enumerate}
 \item[(i)] $\norm{f-B_nf}{1}=O(n^{-1})$;
 \item[(ii)] $\omega_2^\ph(f,t)_1=O(t^2)$;
 \item[(iii)] $f\in AC[0,1]$ and $\ph^2f'\in BV[0,1]$.
\end{enumerate}
Moreover,
\[
 \norm{f-B_nf}{1}=o(n^{-1})
 \quad\Longleftrightarrow\quad f\in\mathcal P_1.
\]
\end{theorem}

\section{Obstructions in the integral metric}\label{obstructions}

In this section, we discuss some essential limitations
of approximation by Bernstein operators in the integral
metric. In particular, we explain why the measures of
smoothness in Theorems~\ref{mixedtheorem}, \ref{mixedk}
and Corollary~\ref{mixedforms} characterize the error
in the mixed rather than the integral metric.

We first recall a simple observation concerning
prescribed point values.

\begin{lemma}\label{density}
Let $X\subset[0,1]$ be a finite set of points and
let $f\in L_p[0,1]$ and $g:X\to\R$. Then there exist functions $f_\varepsilon\in C[0,1]$, $\varepsilon>0$, such that
 $f_\varepsilon|_X=g$ and
\begin{equation*}
 \lim_{\varepsilon\to0}\norm{f_\varepsilon-f}{p}=0.
\end{equation*}
\end{lemma}
\begin{proof}
We first assume that $f\in C[0,1]$.
For sufficiently small $\varepsilon>0$, we put
\[
 f_\varepsilon(x)=f(x)+\sum_{y\in X}(g(y)-f(y))
 \left(1-\frac{|x-y|}{\varepsilon}\right)_+.
\]
Since the supports of the triangular functions in the sum are disjoint, we have $f_\varepsilon|_X=g$ and
\[
 \norm{f_\varepsilon-f}{p}^p\le 2\varepsilon
 \sum_{y\in X}|g(y)-f(y)|^p\longrightarrow0.
\]
The general case follows by density of $C[0,1]$ in $L_p[0,1]$ and a diagonal argument.
\end{proof}

Using Lemma~\ref{density}, we show that the discrete
and integral approximation errors are not comparable
even for a fixed $n\ge2$.

\begin{proposition}\label{noncompare}
Let $n\ge2$. Neither of the inequalities
\begin{equation}\label{fail1}
 \norm{f-B_nf}{\lp}\le C_n\norm{f-B_nf}{p},
\end{equation}
\begin{equation}\label{fail2}
 \norm{f-B_nf}{p}\le C_n\norm{f-B_nf}{\lp}
\end{equation}
can hold for all $f\in C[0,1]$ with a finite constant $C_n$.
\end{proposition}
\begin{proof}
To disprove \eqref{fail1}, we take $g(x)=x^2$ and put
$f(x)=B_ng(x)=x^2+n^{-1}\ph^2(x)$ (see also \eqref{quadratic}).
By Lemma~\ref{density}, applied to $X_n$, there exist functions $f_\varepsilon\in C[0,1]$ such that $(f_\varepsilon)_k=g_k$, $0\le k\le n$, and $\norm{f_\varepsilon-f}{p}\to0$. Then $B_nf_\varepsilon=B_ng=f$ and
$
 \norm{f_\varepsilon-B_nf_\varepsilon}{p}\to0.
$
On the other hand,
\[
 \norm{f_\varepsilon-B_nf_\varepsilon}{\lp}
 =\norm{g-B_ng}{\lp}=\frac1n\norm{\ph^2}{\lp}>0.
\]

To disprove \eqref{fail2}, we take $f(x)=\sin(n\pi x)$.
Then $B_nf=0$ and
\[
 \norm{f-B_nf}{\lp}=0,\quad\text{while}\quad
 \norm{f-B_nf}{p}=\norm f p>0.
\]
\end{proof}

By Proposition~\ref{noncompare}, none of the measures
of smoothness in Theorems~\ref{mixedtheorem}, \ref{mixedk}
and Corollary~\ref{mixedforms} is equivalent to $\norm{f-B_nf}{p}$ on the whole
space $C[0,1]$, even for a fixed $n\ge2$.
Moreover, the quadratic example in the above proof
shows that the strong converse inequality \eqref{sci}
cannot hold with the integral norm on the right-hand side.

We next show that there is a more general obstruction
to obtaining inverse estimates in the integral metric
in terms of measures of smoothness that are continuous
with respect to the $L_p$-norm.

\begin{proposition}\label{functional}
Let $n\ge2$ and let $\Omega_n:C[0,1]\to[0,\infty)$ be a functional continuous with respect to the $L_p$-norm. The inequality
\begin{equation}\label{failinverse}
 \Omega_n(f)\le C_n\norm{f-B_nf}{p},\qquad f\in C[0,1],
\end{equation}
holds if and only if
\begin{equation}\label{enbound}
 \Omega_n(f)\le C_n E_n(f)_p,\qquad f\in C[0,1].
\end{equation}
\end{proposition}
\begin{proof}
Suppose that \eqref{failinverse} holds. Fix $f\in C[0,1]$ and $P\in\mathcal P_n$. Since the Bernstein basis spans $\mathcal P_n$, there exists a function $g$ on $X_n$ such that $B_ng=P$. By Lemma~\ref{density}, there exist functions $f_\varepsilon\in C[0,1]$ such that $B_nf_\varepsilon=P$ and $\norm{f_\varepsilon-f}{p}\to0$. Therefore,
\[
 \Omega_n(f)=\lim_{\varepsilon\to0}\Omega_n(f_\varepsilon)
 \le C_n\lim_{\varepsilon\to0}\norm{f_\varepsilon-P}{p}
 =C_n\norm{f-P}{p}.
\]
Taking the infimum over $P\in\mathcal P_n$, we obtain \eqref{enbound}. The converse follows from $E_n(f)_p\le\norm{f-B_nf}{p}$.
\end{proof}

In particular, if $\Omega_n$ does not vanish identically
on $\mathcal P_n$, it cannot be complemented by any
nonnegative functional $\Psi_n$ to obtain an equivalence
\begin{equation*}
 \norm{f-B_nf}{p}\asymp\Omega_n(f)+\Psi_n(f),
 \qquad f\in C[0,1],
\end{equation*}
even with constants depending on $n$. This applies, in particular, to the ordinary and
Ditzian--Totik moduli of smoothness of order $r\le n$
and to the corresponding $K$-functionals.

The limitations discussed above are not specific to
Bernstein operators. The following proposition shows
that the approximation errors of distinct sampling
operators cannot be compared in the integral metric
on the whole space $C[0,1]$.

\begin{proposition}\label{operatorindependence}
Let $G,Q:C[0,1]\to L_p[0,1]$ be two sampling operators based on finite sets $X,Y\subset[0,1]$, respectively. If
\begin{equation}\label{operatorcomparison}
 \norm{f-Qf}{p}\le C\norm{f-Gf}{p},\qquad f\in C[0,1],
\end{equation}
then $G=Q$.
\end{proposition}
\begin{proof}
Fix $g\in C[0,1]$. By Lemma~\ref{density}, applied to the set $X\cup Y$, there exist functions $f_\varepsilon\in C[0,1]$ such that
\[
 f_\varepsilon|_{X\cup Y}=g|_{X\cup Y},\qquad
 \norm{f_\varepsilon-Gg}{p}\to0.
\]
Since $Gf_\varepsilon=Gg$ and $Qf_\varepsilon=Qg$, by \eqref{operatorcomparison} we obtain
\begin{align*}
 \norm{Gg-Qg}{p}
 &\le \norm{Gg-f_\varepsilon}{p}
 +\norm{f_\varepsilon-Qg}{p}\le (1+C)\norm{f_\varepsilon-Gg}{p}\to0.
\end{align*}
\end{proof}

In particular, the integral approximation errors
of two distinct sampling operators cannot be
equivalent to the same measure of smoothness,
even if the operators are based on the same sampling set. As a consequence, the integral approximation error
of Bernstein operators cannot be characterized by a measure of smoothness
that is quasi-monotone in its scale parameter.

\begin{corollary}\label{quasimonotone}
There is no nonnegative functional $\Omega(f,t)_p$ on $C[0,1]\times(0,1]$ satisfying
\begin{equation}\label{quasimon}
 \Omega(f,t)_p\le C\Omega(f,s)_p,\qquad 0<t\le s\le1,
\end{equation}
for which
\begin{equation}\label{quasifail}
 \norm{f-B_nf}{p}\asymp\Omega(f,n^{-1})_p,
 \qquad f\in C[0,1],\quad n\ge2,
\end{equation}
with constants independent of $f$ and $n$.
\end{corollary}
\begin{proof}
By \eqref{quasimon} and \eqref{quasifail},
\[
 \norm{f-B_{n+1}f}{p}\lesssim\norm{f-B_nf}{p}.
\]
Proposition~\ref{operatorindependence} would imply $B_{n+1}=B_n$, which is false.
\end{proof}

Note that Corollary~\ref{quasimonotone} does not require
$\Omega$ to be continuous with respect to the $L_p$-norm.

\section{Auxiliary results}

\subsection{Stability and approximation estimates}
\begin{lemma}\label{bern}
For any function $f$ on $X_n$,
\begin{equation}\label{stabcont}
 \norm{B_nf}{p}\le\norm f{\lp},
\end{equation}
\begin{equation}\label{stab}
 \norm{B_nf}{\lp}\le 2^{1/p}\norm f{\lp},
\end{equation}
\begin{equation}\label{derivbound}
 \norm{\ph^2(B_nf)''}{p}\le Cn\norm f{\lp}.
\end{equation}
\end{lemma}

\begin{proof}
Inequality \eqref{stabcont} follows from~\cite[Lemma~4.1, pp.~67--68]{SP}.

By monotonicity of $p_{n,k}$ on either side of $k/n$
and \eqref{betamom}, we have
\[
 \sum_{j=0}^np_{n,k}(j/n)
 \le n\int_0^1p_{n,k}(x)\,dx
 +p_{n,k}(k/n)\le2.
\]
Hence, by Jensen's inequality and \eqref{partition}, we obtain
\begin{align*}
 \norm{B_nf}{\lp}^p
 \le\frac1{n+1}\sum_{k=0}^n|f_k|^p
 \sum_{j=0}^np_{n,k}(j/n)\le2\norm f{\lp}^p.
\end{align*}

To prove \eqref{derivbound}, we use the following
known estimate from \cite[Theorem~9.4.1, p.~125]{DT}:
\[
 \norm{\ph^2(K_nF)''}{p}\le Cn\norm Fp,
\]
where $K_n$ is the Bernstein--Kantorovich operator
given by
\[
 K_nF(x)=(n+1)\sum_{k=0}^np_{n,k}(x)
 \int_{k/(n+1)}^{(k+1)/(n+1)}F(t)\,dt.
\]
Taking $F(t)=f_k$ on $[k/(n+1),(k+1)/(n+1))$,
$k=0,\ldots,n$, we have $K_nF=B_nf$ and
$\norm Fp=\norm f{\lp}$, so that the above estimate
yields \eqref{derivbound}.
\end{proof}

To obtain direct estimates in the discrete metric,
we use an integral representation of the approximation
error of Bernstein operators involving the kernels
$H_n$ defined below.
For $0<t<1$, we put
\[
 S_t(x)=(x-t)_+-x(1-t)
 =-\begin{cases}
 x(1-t), & x\le t,\\
 t(1-x), & x>t,
 \end{cases}
\]
and
\[
 H_n(x,t)=B_nS_t(x)-S_t(x).
\]

\begin{lemma}\label{green}
For $g\in C^2[0,1]$,
\begin{equation}\label{greenrep}
 B_ng(x)-g(x)=\int_0^1 H_n(x,t)g''(t)\,dt.
\end{equation}
Moreover, the following estimates hold:
\begin{equation}\label{greenpos}
 0\le H_n(x,t)\le\ph^2(t),
\end{equation}
\begin{equation}\label{greenrow}
 \int_0^1\frac{H_n(x,t)}{\ph^2(t)}\,dt\le7h,
\end{equation}
\begin{equation}\label{greencol}
 \int_0^1 H_n(x,t)\,dx\le h\ph^2(t),
\end{equation}
\begin{equation}\label{greengrid}
 \sum_{j=0}^n H_n(j/n,t)\le3\ph^2(t).
\end{equation}
\end{lemma}

\begin{proof}
By \cite[(2), pp.~424--425]{Iv84}, we have
\begin{equation}\label{greenbase}
 g(x)=(1-x)g(0)+xg(1)+\int_0^1 S_t(x)g''(t)\,dt.
\end{equation}
Applying $B_n-I$ to \eqref{greenbase} and using \eqref{affine}, we obtain \eqref{greenrep}. For the positivity of $H_n$ and the estimates
\eqref{greenrow}--\eqref{greencol}, see
\cite[Lemma~2, p.~425]{Iv84}. Since $-\ph^2(t)\le S_t\le0$, we have $H_n(x,t)\le-S_t(x)\le\ph^2(t)$. By \eqref{firstder}, \eqref{partition}, and the inequalities
\[
 t-1\le n\bigl(S_t((k+1)/n)-S_t(k/n)\bigr)\le t,
\]
it follows that $t-1\le(B_nS_t)'\le t$. Thus $H_n(\cdot,t)$ is nondecreasing on $[0,t]$ and nonincreasing on $[t,1]$. Comparing the sum with the integral on the two monotonicity intervals and using \eqref{greenpos} and \eqref{greencol}, we obtain
\begin{align*}
 \sum_{j=0}^n H_n(j/n,t)
 \le n\int_0^1 H_n(x,t)\,dx+2\ph^2(t)\le3\ph^2(t).
\end{align*}
\end{proof}

\begin{lemma}\label{directlemma}
For $g\in C^2[0,1]$,
\begin{equation}\label{directcont}
 \norm{g-B_ng}{p}\le Ch\norm{\ph^2g''}{p},
\end{equation}
\begin{equation}\label{direct}
 \norm{g-B_ng}{\lp}\le Ch\norm{\ph^2g''}{p}.
\end{equation}
\end{lemma}
\begin{proof}
Inequality \eqref{directcont} is proved in~\cite[Lemma 3]{Iv84}. By \eqref{greenrep} and \eqref{greenrow}, H\"older's inequality gives
\[
 |B_ng(x)-g(x)|^p\le (7h)^{p-1}\int_0^1\frac{H_n(x,t)}{\ph^2(t)}|\ph^2(t)g''(t)|^p\,dt.
\]
Summing over the grid and using \eqref{greengrid}, we obtain
\begin{align*}
 \norm{B_ng-g}{\lp}^p
 &\le\frac{(7h)^{p-1}}{n+1}\int_0^1
 \frac{\sum_{j=0}^nH_n(j/n,t)}{\ph^2(t)}|\ph^2(t)g''(t)|^p\,dt\le C h^p\norm{\ph^2g''}{p}^p.
\end{align*}
\end{proof}

We also need the following estimates for the piecewise
linear interpolation operator $I_n$ on $X_n$.

\begin{lemma}\label{lin}
For a function $f$ on $X_n$ and $g\in C^2[0,1]$,
\begin{equation}\label{linstab}
 \norm{I_nf}{p}\asymp\norm f{\lp},
\end{equation}
\begin{equation}\label{linest}
 \norm{g-I_ng}{p}\le2h\norm{\ph^2g''}{p}.
\end{equation}
\end{lemma}
\begin{proof}
The equivalence \eqref{linstab} follows immediately
from the equivalence of norms on $\mathcal P_1$
by rescaling and summing over the intervals
$[k/n,(k+1)/n]$.

Further, on an interval $[a,b]=[kh,(k+1)h]$,
applying \eqref{greenbase} after an affine change
of variables, we obtain
\[
 g(x)-I_ng(x)=\int_a^b
 \left((x-t)_+-\frac{(x-a)(b-t)}{b-a}\right)g''(t)\,dt.
\]
Since
\[
 \left|(x-t)_+-\frac{(x-a)(b-t)}{b-a}\right|
 \le\min(t-a,b-t)\le2\ph^2(t),
\]
where the last inequality follows from \eqref{weightdist},
by H\"older's inequality we have
\[
 \int_a^b|g(x)-I_ng(x)|^p\,dx
 \le2^ph\left(\int_a^b|\ph^2(t)g''(t)|\,dt\right)^p
 \le2^ph^p\int_a^b|\ph^2(t)g''(t)|^p\,dt.
\]
Summing over the intervals $[kh,(k+1)h]$,
$k=0,\ldots,n-1$, we get \eqref{linest}.
\end{proof}


To estimate $f-g$, where $g$ satisfies \eqref{resolvent},
in terms of $f-B_nf$, we introduce the functions
\begin{equation}\label{qpH}
 q_{n,k}(x)=p_{n,k}(x)-\frac{H_n(x,k/n)}{\ph_k^2},
 \qquad 1\le k<n.
\end{equation}
The following lemma establishes the properties of
$q_{n,k}$ needed in the proof of Theorem~\ref{disck}.

\begin{lemma}\label{kernel}
For $n\ge2$ and $1\le k<n$,
\begin{equation}\label{positivity}
 0\le q_{n,k}(x)\le p_{n,k}(x),\qquad q_{n,k}(k/n)=0.
\end{equation}
Moreover,
\begin{equation}\label{qexplicit}
 q_{n,k}(x)=\begin{cases}
 \displaystyle\frac{k/n-x}{\ph_k^2}\sum_{l=k}^{n-1}p_{n-1,l}(x),&x\le k/n,\\[6pt]
 \displaystyle\frac{x-k/n}{\ph_k^2}\sum_{l=0}^{k-1}p_{n-1,l}(x),&x\ge k/n,
 \end{cases}
\end{equation}
and the following estimates hold:
\begin{equation}\label{rowsum}
 \sum_{k=1}^{n-1}q_{n,k}(x)\le1,\qquad x\in[0,1],
\end{equation}
\begin{equation}\label{col}
 \max_{1\le k<n}\sum_{j=1}^{n-1}q_{n,k}(j/n)\le\frac{25}{26}.
\end{equation}
\end{lemma}
\begin{proof}
We first prove \eqref{qexplicit}. By \eqref{affine},
for $x\le k/n$, we have
\[
 H_n(x,k/n)=\frac1n\sum_{l=k+1}^n(l-k)p_{n,l}(x).
\]
Using the identity $(l/n)p_{n,l}(x)=xp_{n-1,l-1}(x)$
and \eqref{recurrence}, we can rewrite the above
expression as follows:
\begin{align*}
 H_n(x,k/n)
 &=x\sum_{l=k}^{n-1}p_{n-1,l}(x)-\frac kn\sum_{l=k+1}^np_{n,l}(x)\\
 &=\left(x-\frac kn\right)\sum_{l=k}^{n-1}p_{n-1,l}(x)
 +\frac kn(1-x)p_{n-1,k}(x)\\
 &=\left(x-\frac kn\right)\sum_{l=k}^{n-1}p_{n-1,l}(x)+\ph_k^2p_{n,k}(x).
\end{align*}
This gives the first identity in \eqref{qexplicit}.
The second one follows by symmetry, using
\eqref{reflection} and $S_t(x)=S_{1-t}(1-x)$.
The nonnegativity of $q_{n,k}$ and the equality
$q_{n,k}(k/n)=0$ follow directly from
\eqref{qexplicit}, while the upper bound in
\eqref{positivity} follows from \eqref{greenpos}.

The estimate \eqref{rowsum} follows from \eqref{positivity} and \eqref{partition}.

To prove \eqref{col}, we substitute \eqref{tailleft}
and \eqref{tailright} into \eqref{qexplicit} and
interchange summation and integration, which gives
\begin{align*}
 \sum_{j=1}^{n-1}q_{n,k}(j/n)
 &=\frac{n-1}{n\ph_k^2}\bigg(
 \int_0^{k/n}p_{n-2,k-1}(t)\sum_{nt\le j<k}(k-j)\,dt\\
 &\hspace{25mm}+\int_{k/n}^1p_{n-2,k-1}(t)\sum_{k<j\le nt}(j-k)\,dt\bigg).
\end{align*}
Here the inner sums are over $1\le j<n$, and both are bounded by $((nt-k)^2+|nt-k|)/2$.
Hence, by \eqref{centralmoment} and \eqref{absmoment}, we have
\begin{align*}
 \sum_{j=1}^{n-1}q_{n,k}(j/n)
 &\le\frac{n-1}{2n\ph_k^2}\int_0^1p_{n-2,k-1}(t)
 \bigl((nt-k)^2+|nt-k|\bigr)\,dt\\
 &=\frac{n}{2(n+1)}+p_{n,k}(k/n).
\end{align*}
At the same time, for $n\ge3$, using the ratios of
the adjacent basis polynomials at $k/n$, we obtain
\begin{align*}
 1&\ge p_{n,k-1}(k/n)+p_{n,k}(k/n)+p_{n,k+1}(k/n)\\
 &=p_{n,k}(k/n)
 \left(\frac{n-k}{n-k+1}+1+\frac{k}{k+1}\right)\ge\frac{13}{6}p_{n,k}(k/n).
\end{align*}
Combining the above estimates, for $n\ge3$ we obtain
\[
 \sum_{j=1}^{n-1}q_{n,k}(j/n)
 \le\frac12+\frac6{13}=\frac{25}{26}.
\]
Finally, since $q_{2,1}(1/2)=0$ by \eqref{positivity},
inequality \eqref{col} holds for all $n\ge2$.
\end{proof}

\begin{lemma}\label{pointwise}
For any function $g$ on $X_n$,
\begin{equation}\label{greendisc}
 g(x)=(1-x)g_0+xg_n+n\sum_{k=1}^{n-1}(\Delta_{1/n}^2g)_kS_{k/n}(x),\qquad x\in X_n.
\end{equation}
In particular,
\begin{equation}\label{pointwise-est}
 |g(x)-B_ng(x)|\le nB_n(\ph^2|\Delta_{1/n}^2g|)(x),\qquad x\in X_n,
\end{equation}
\begin{equation}\label{directdisc}
 \norm{g-B_ng}{\lp}\le Cn\norm{\ph^2\Delta_{1/n}^2g}{\lp}.
\end{equation}
\end{lemma}

\begin{proof}
We put
\[
 G(x)=(1-x)g_0+xg_n
 +n\sum_{k=1}^{n-1}(\Delta_{1/n}^2g)_kS_{k/n}(x).
\]
Clearly, $G_0=g_0$ and $G_n=g_n$. Moreover, since
\[
 (\Delta_{1/n}^2S_{k/n})_j
 =\begin{cases}
  1/n, & j=k,\\
  0, & j\ne k,
 \end{cases}
 \qquad 1\le j<n,
\]
we have
\[
 (\Delta_{1/n}^2(G-g))_j=0,\qquad 1\le j<n.
\]
It follows that $G-g$ is linear on $X_n$.
As $G_0-g_0=G_n-g_n=0$, we obtain that $G=g$ on $X_n$,
which proves \eqref{greendisc}.

Next, using \eqref{greendisc} and \eqref{affine}, we obtain
\begin{equation}\label{discrep}
 g(x)-B_ng(x)
 =-n\sum_{k=1}^{n-1}(\Delta_{1/n}^2g)_k
 H_n(x,k/n),\qquad x\in X_n.
\end{equation}
Therefore, by \eqref{positivity} and~\eqref{qpH}, we have
\begin{align*}
 |g(x)-B_ng(x)|
 &\le n\sum_{k=1}^{n-1}
 |(\Delta_{1/n}^2g)_k|H_n(x,k/n)\le n\sum_{k=1}^{n-1}
 \ph_k^2|(\Delta_{1/n}^2g)_k|p_{n,k}(x),
\end{align*}
which proves \eqref{pointwise-est}.
Finally, \eqref{directdisc} follows from
\eqref{pointwise-est} and \eqref{stab}.
\end{proof}

\subsection{Estimates of differences and local averages}
\begin{lemma}\label{differences}
For any $f\in L_p[0,1]$,
\begin{equation}\label{diffbound}
 \left(\frac1h\int_0^{h/2}
 \norm{\widetilde\Delta_t^2f}{\lp}^p\,dt\right)^{1/p}
 \le C(\norm f p+\norm f{\lp}).
\end{equation}
Moreover, for $g\in C^2[0,1]$,
\begin{equation}\label{smooth}
 \norm{\widetilde\Delta_t^2g}{\lp}
 \le Ch\norm{\ph^2g''}{p},
 \qquad 0<t\le h/2.
\end{equation}
\end{lemma}
\begin{proof}
Put $J_k=[(k-1/2)h,(k+1/2)h]$ for $1\le k<n$, $J_0=[0,h]$, and $J_n=[1-h,1]$. By the definition of $\widetilde\Delta_t^2f$
and the bounded overlap of $J_k$, we obtain
\begin{align*}
 \frac1h\int_0^{h/2}\norm{\widetilde\Delta_t^2f}{\lp}^p\,dt
 &\lesssim\frac1{h(n+1)}\sum_{k=0}^n
 \left(\int_{J_k}|f(s)|^p\,ds+h|f_k|^p\right)\lesssim\norm f p^p+\norm f{\lp}^p,
\end{align*}
which proves~\eqref{diffbound}.

Further, let $0<t\le h/2$.
By the integral representation of the second difference
and \eqref{weightlocal}, for $1\le k<n$, we have
\begin{equation}\label{diffintegral}
 |(\widetilde\Delta_t^2g)_k|
 \le\int_{kh-t}^{kh+t}(t-|s-kh|)|g''(s)|\,ds\le2\int_{J_k}|\ph^2(s)g''(s)|\,ds,
\end{equation}
where we used that
$t-|s-kh|\le h/2\le\ph_k^2\le2\ph^2(s)$ on $J_k$. At the left endpoint, by \eqref{weightdist},
\begin{align*}
 |\widetilde\Delta_t^2g(0)|
 &=\left|\int_0^t s g''(s)\,ds
 +\int_t^{2t}(2t-s)g''(s)\,ds\right|\le2\int_0^h|\ph^2(s)g''(s)|\,ds,
\end{align*}
since $\min(s,2t-s)\le\min(s,1-s)\le2\ph^2(s)$
for $0\le s\le2t$.
The estimate at the right endpoint $x=1$ is obtained similarly. Finally, H\"older's inequality and the bounded overlap of $J_k$ yield
\[
 \norm{\widetilde\Delta_t^2g}{\lp}^p\le\frac{2^ph^{p-1}}{n+1}\sum_{k=0}^n\int_{J_k}|\ph^2(s)g''(s)|^pds
 \lesssim h^p\norm{\ph^2g''}{p}^p.
\]
\end{proof}

The definition of $A_h$ gives the following useful formula
\begin{equation}\label{avgid}
 f(x)-A_hf(x)=\begin{cases}
 -\displaystyle\frac1h\int_0^{h/2}\widetilde\Delta_t^2f(x)\,dt,&x\in X_n\setminus\{0,1\},\\[4pt]
 \displaystyle\frac2h\int_0^{h/2}\widetilde\Delta_t^2f(x)\,dt,&x=0,1.
 \end{cases}
\end{equation}

\begin{lemma}\label{mesh}
For $f\in L_p[0,1]$ and $g\in C^2[0,1]$,
\begin{equation}\label{avg}
 \norm{A_hf}{\lp}\le C\norm f p,
\end{equation}
\begin{equation}\label{diff}
 \norm{f-A_hf}{\lp}
 \le\frac2h\int_0^{h/2}
 \norm{\widetilde\Delta_t^2f}{\lp}\,dt,
\end{equation}
and
\begin{equation}\label{avgsmooth}
 \norm{g-A_hg}{\lp}\le Ch\norm{\ph^2g''}{p}.
\end{equation}
\end{lemma}
\begin{proof}
Let $J_k$, $0\le k\le n$, be as in the proof
of Lemma~\ref{differences}. By the definition of $A_h$, H\"older's inequality,
and the bounded overlap of $J_k$, we have
\[
 \norm{A_hf}{\lp}^p
 =\frac1{n+1}\sum_{k=0}^n|(A_hf)_k|^p
 \le\frac{3^p}{h(n+1)}
 \sum_{k=0}^n\int_{J_k}|f(s)|^p\,ds
 \lesssim\norm f p^p.
\]
Inequality \eqref{diff} follows from \eqref{avgid}
and Minkowski's inequality.
Finally, \eqref{diff} and \eqref{smooth}
give \eqref{avgsmooth}.
\end{proof}

\subsection{A local sampling inequality}

For convenience, we put
\[
 \norm{g}{\ell_p^{n,\circ}}
 :=\left(\frac1{n+1}\sum_{k=1}^{n-1}|g_k|^p\right)^{1/p}.
\]

\begin{lemma}\label{localtrace}
Let $r\ge2$ be an integer, $g\in C^r[0,1]$
and $0<s\le1/(2n)$. Then
\begin{equation}\label{localtraceineq}
 \norm{g}{\lpi}
 \le C(ns)^{-1/p}\left(\norm gp+(s\sqrt n)^r\norm{\ph^rg^{(r)}}p\right),
\end{equation}
where $C$ depends only on $p$ and $r$.
\end{lemma}
\begin{proof}
Put $J_k=[k/n-s,k/n+s]$, $1\le k<n$.
By \cite[Lemma~2, p.~197]{Iv86mod} and the standard inequality
$\omega_r(g,t)_{L_p(J_k)}
\le t^r\norm{g^{(r)}}{L_p(J_k)}$, we obtain
\begin{align*}
 |g_k|
 &\lesssim s^{-1/p}\norm g{L_p(J_k)}
 +\int_0^{2s}\frac{\omega_r(g,t)_{L_p(J_k)}}{t^{1+1/p}}\,dt\\
 &\lesssim s^{-1/p}\norm g{L_p(J_k)}
 +s^{r-1/p}\norm{g^{(r)}}{L_p(J_k)}.
\end{align*}
Here $\omega_r(\cdot,t)_{L_p(J_k)}$ denotes the
ordinary modulus of smoothness of order $r$ on $J_k$. Since $\ph(x)\gtrsim n^{-1/2}$ on $J_k$
and the intervals $J_k$ have disjoint interiors,
it follows that
\begin{align*}
 \frac1{n+1}\sum_{k=1}^{n-1}|g_k|^p
 &\lesssim\frac1{ns}\sum_{k=1}^{n-1}
 \left(\norm g{L_p(J_k)}^p
 +(s\sqrt n)^{rp}
 \norm{\ph^rg^{(r)}}{L_p(J_k)}^p\right)\\
 &\lesssim\frac1{ns}
 \left(\norm g p^p
 +(s\sqrt n)^{rp}
 \norm{\ph^rg^{(r)}}p^p\right),
\end{align*}
which proves \eqref{localtraceineq}.
\end{proof}

\section{Proofs of the main results}

\subsection{Proof of Theorem~\ref{disck}}

For $n=1$, the discrete error is zero and
\eqref{resolvent} reduces to $g=f$ on $X_1$.
Thus, let $n\ge2$.
For any function $g$ on $X_n$, by \eqref{stab}
and \eqref{directdisc}, we obtain
\begin{align*}
 \norm{f-B_nf}{\lp}
 &\le\norm{f-g}{\lp}
 +\norm{B_n(f-g)}{\lp}+\norm{g-B_ng}{\lp}\\
 &\lesssim\norm{f-g}{\lp}
 +n\norm{\ph^2\Delta_{1/n}^2g}{\lp}.
\end{align*}
Taking the infimum gives the direct inequality in \eqref{dk}.

For the reverse inequality, consider the system
\eqref{resolvent}. Its equations at the endpoints
are $g_0=f_0$ and $g_n=f_n$.
At the interior nodes, we have
\[
 (1+2n\ph_k^2)g_k
 -n\ph_k^2(g_{k-1}+g_{k+1})=f_k,\qquad 1\le k<n.
\]
Since $1+2n\ph_k^2>2n\ph_k^2$,
the coefficient matrix of this system is strictly
diagonally dominant by rows and hence nonsingular.
Thus, \eqref{resolvent} has a unique solution $g$.

We now put $u=f-g=-n\ph^2\Delta_{1/n}^2g$,
so that $u_0=u_n=0$. By \eqref{discrep} and the definition of $u_k$, we have
\[
 g(x)-B_ng(x)=\sum_{k=1}^{n-1}
 u_k\frac{H_n(x,k/n)}{\ph_k^2},
 \qquad x\in X_n.
\]
Since $f=g+u$, the definition of $q_{n,k}$ yields
\begin{align}
 f(x)-B_nf(x)
 &=u(x)-B_nu(x)+g(x)-B_ng(x)\notag\\
 &=u(x)-\sum_{k=1}^{n-1}u_kp_{n,k}(x)
 +\sum_{k=1}^{n-1}u_k\frac{H_n(x,k/n)}{\ph_k^2}\notag\\
 &=u(x)-\sum_{k=1}^{n-1}u_kq_{n,k}(x),
 \qquad x\in X_n.\label{residual}
\end{align}
Further, by \eqref{rowsum} and~\eqref{positivity}, Jensen's inequality gives
\[
 \left|\sum_{k=1}^{n-1}u_kq_{n,k}(j/n)\right|^p
 \le\sum_{k=1}^{n-1}|u_k|^pq_{n,k}(j/n).
\]
Summing over $j$ and using \eqref{col} together
with $q_{n,k}(0)=q_{n,k}(1)=0$, we obtain
\begin{align*}
 \bigg\Vert\sum_{k=1}^{n-1}u_kq_{n,k}\bigg\Vert_{\lp}^p
 &\le\frac1{n+1}\sum_{k=1}^{n-1}|u_k|^p
 \sum_{j=1}^{n-1}q_{n,k}(j/n)\le\frac{25}{26}\norm u{\lp}^p.
\end{align*}
Combining this estimate with \eqref{residual},
we conclude that
\[
 \bigl(1-(25/26)^{1/p}\bigr)\norm u{\lp}
 \le\norm{f-B_nf}{\lp}.
\]
Consequently,
\[
 \norm{f-g}{\lp}
 +n\norm{\ph^2\Delta_{1/n}^2g}{\lp}
 =2\norm u{\lp}\lesssim\norm{f-B_nf}{\lp}.
\]
This proves the reverse inequality in \eqref{dk}
and the realization \eqref{dk-realization}.

\subsection{Proof of Theorem~\ref{scitheorem}}

For $n=1$, the inequality is immediate.
Let $n\ge2$, and let $g$ be the solution of
\eqref{resolvent}. Put
$u=f-g=-n\ph^2\Delta_{1/n}^2g$.
By \eqref{deriv} we have
\begin{align*}
 n^{-1}\ph^2(B_nf)''
 &=n^{-1}\ph^2(B_nu)''+n^{-1}\ph^2(B_ng)''\\
 &=n^{-1}\ph^2(B_nu)''
 +nB_n(\ph^2\Delta_{1/n}^2g)\\
 &=n^{-1}\ph^2(B_nu)''-B_nu.
\end{align*}
Combining the above identity with \eqref{derivbound},
\eqref{stabcont}, and \eqref{dk-realization}, we obtain
\begin{align*}
 n^{-1}\norm{\ph^2(B_nf)''}{p}
 &\le n^{-1}\norm{\ph^2(B_nu)''}{p}
 +\norm{B_nu}{p}\\
 &\lesssim\norm u{\lp}
 =\norm{f-g}{\lp}
 \lesssim\norm{f-B_nf}{\lp},
\end{align*}
which proves \eqref{sci}.

\subsection{Proof of Corollary~\ref{nodalk}}

For any $g\in C^2[0,1]$, by \eqref{stab}
and \eqref{direct}, we have
\begin{align*}
 \norm{f-B_nf}{\lp}
 &\le\norm{f-g}{\lp}
 +\norm{B_n(f-g)}{\lp}
 +\norm{g-B_ng}{\lp}\\
 &\lesssim\norm{f-g}{\lp}
 +h\norm{\ph^2g''}{p}.
\end{align*}
Thus, taking the infimum and using \eqref{sci}, we obtain
\begin{align*}
 \norm{f-B_nf}{\lp}
 &\lesssim\inf_{g\in C^2[0,1]}
 \{\norm{f-g}{\lp}+h\norm{\ph^2g''}{p}\}\\
 &\le\inf_{P\in\mathcal P_n}
 \{\norm{f-P}{\lp}+h\norm{\ph^2P''}{p}\}\\
 &\le\norm{f-B_nf}{\lp}
 +h\norm{\ph^2(B_nf)''}{p}\\
 &\lesssim\norm{f-B_nf}{\lp},
\end{align*}
which completes the proof.

\subsection{Proof of Theorem~\ref{discmod}}
By \eqref{linstab} and \eqref{linest}, for $g\in C^2[0,1]$, we have
\[
 \norm{I_nf-g}{p}\le\norm{I_nf-I_ng}{p}+\norm{I_ng-g}{p}
 \lesssim\norm{f-g}{\lp}+h\norm{\ph^2g''}{p}
\]
and
\[
 \norm{f-g}{\lp}\lesssim\norm{I_nf-I_ng}{p}
 \lesssim\norm{I_nf-g}{p}+h\norm{\ph^2g''}{p}.
\]
Consequently, by \eqref{ck} and \eqref{dt}, we obtain
\begin{align*}
 \norm{f-B_nf}{\lp}
 &\asymp\inf_{g\in C^2[0,1]}\{\norm{f-g}{\lp}+h\norm{\ph^2g''}{p}\}\\
 &\asymp\inf_{g\in C^2[0,1]}\{\norm{I_nf-g}{p}+h\norm{\ph^2g''}{p}\}\\
 &\asymp\omega_2^\ph(I_nf,n^{-1/2})_p.
\end{align*}

\subsection{Proof of Theorem~\ref{mixedk}}
For $g\in C^2[0,1]$, by \eqref{stabcont} and \eqref{directcont}, we have
\begin{align*}
 \norm{f-B_nf}{p}
 &\le\norm{f-g}{p}+\norm{B_n(f-g)}{p}+\norm{g-B_ng}{p}\\
 &\lesssim\norm{f-g}{p}+\norm{f-g}{\lp}+h\norm{\ph^2g''}{p}.
\end{align*}
Similarly, by \eqref{stab} and \eqref{direct}, we get
\[
 \norm{f-B_nf}{\lp}\lesssim\norm{f-g}{\lp}+h\norm{\ph^2g''}{p}.
\]
Adding these estimates and taking the infimum over \(g\), we obtain
\begin{align*}
 \norm{f-B_nf}{p}+\norm{f-B_nf}{\lp}&\lesssim\inf_{g\in C^2[0,1]}\{\norm{f-g}{p}+\norm{f-g}{\lp}+h\norm{\ph^2g''}{p}\}\\
 &\le\inf_{P\in\mathcal P_n}\{\norm{f-P}{p}+\norm{f-P}{\lp}+h\norm{\ph^2P''}{p}\}\\
 &\le\norm{f-B_nf}{p}+\norm{f-B_nf}{\lp}+h\norm{\ph^2(B_nf)''}{p}\\
 &\lesssim\norm{f-B_nf}{p}+\norm{f-B_nf}{\lp},
\end{align*}
where the last inequality follows from \eqref{sci}. This proves \eqref{kmix} and both assertions concerning the infimum.

\subsection{Proof of Theorem~\ref{mixedtheorem}}
For $g\in C^2[0,1]$, by H\"older's inequality,
\eqref{diffbound} and \eqref{smooth}, we have
\begin{align*}
 \frac1h\int_0^{h/2}\norm{\widetilde\Delta_t^2f}{\lp}\,dt
 &\le\frac1h\int_0^{h/2}
 \norm{\widetilde\Delta_t^2(f-g)}{\lp}\,dt+\frac1h\int_0^{h/2}
 \norm{\widetilde\Delta_t^2g}{\lp}\,dt\\
 &\lesssim\norm{f-g}{p}+\norm{f-g}{\lp}
 +h\norm{\ph^2g''}{p}.
\end{align*}
Adding the estimate from \eqref{dt} and taking the infimum, we get
\begin{align}
 &\frac1h\int_0^{h/2}\norm{\widetilde\Delta_t^2f}{\lp}\,dt+\omega_2^\ph(f,\sqrt h)_p\notag\\
 &\qquad\lesssim\inf_{g\in C^2[0,1]}\{\norm{f-g}{p}+\norm{f-g}{\lp}+h\norm{\ph^2g''}{p}\}.\label{semiupper}
\end{align}
On the other hand, inequalities \eqref{avg} and \eqref{avgsmooth} yield
\begin{align*}
 \norm{f-g}{\lp}&\le\norm{f-A_hf}{\lp}+\norm{A_h(f-g)}{\lp}+\norm{A_hg-g}{\lp}\\
 &\lesssim\norm{f-A_hf}{\lp}+\norm{f-g}{p}+h\norm{\ph^2g''}{p}.
\end{align*}
Consequently,
\begin{align}
 &\inf_{g\in C^2[0,1]}
 \{\norm{f-g}{p}+\norm{f-g}{\lp}
 +h\norm{\ph^2g''}{p}\}\notag\\
 &\quad\lesssim\norm{f-A_hf}{\lp}
 +\inf_{g\in C^2[0,1]}
 \{\norm{f-g}{p}+h\norm{\ph^2g''}{p}\}\notag\\
 &\quad\asymp\norm{f-A_hf}{\lp}
 +\omega_2^\ph(f,\sqrt h)_p,\label{semilower}
\end{align}
where the last equivalence follows from \eqref{dt}.
Combining \eqref{semiupper}, \eqref{kmix},
\eqref{semilower} and \eqref{diff}, we obtain
\begin{align*}
 \omega_2^\ph(f,\sqrt h)_p+\frac1h\int_0^{h/2}
 \norm{\widetilde\Delta_t^2f}{\lp}\,dt
 &\lesssim\norm{f-B_nf}{p}+\norm{f-B_nf}{\lp}\\
 &\lesssim\omega_2^\ph(f,\sqrt h)_p+\norm{f-A_hf}{\lp}\\
 &\lesssim\omega_2^\ph(f,\sqrt h)_p+\frac1h\int_0^{h/2}
 \norm{\widetilde\Delta_t^2f}{\lp}\,dt,
\end{align*}
which proves \eqref{semi}.

\subsection{Proof of Corollary~\ref{mixedforms}}
The concluding  estimates in the proof of Theorem~\ref{mixedtheorem}
also give \eqref{forms}.
By Minkowski's inequality, \eqref{diffbound}
and \eqref{smooth}, for any $g\in C^2[0,1]$, we have
\begin{align*}
 &\left(\frac1h\int_0^{h/2}
 \norm{\widetilde\Delta_t^2f}{\lp}^p\,dt\right)^{1/p}\\
 &\quad\le\left(\frac1h\int_0^{h/2}
 \norm{\widetilde\Delta_t^2(f-g)}{\lp}^p\,dt\right)^{1/p}
 +\left(\frac1h\int_0^{h/2}
 \norm{\widetilde\Delta_t^2g}{\lp}^p\,dt\right)^{1/p}\\
 &\quad\lesssim\norm{f-g}{p}+\norm{f-g}{\lp}
 +h\norm{\ph^2g''}{p}.
\end{align*}
Consequently, by \eqref{semi}, \eqref{dt}, \eqref{kmix}, and H\"older's inequality, we obtain
\begin{align*}
 \norm{f-B_nf}{p}+\norm{f-B_nf}{\lp}
 &\asymp\omega_2^\ph(f,\sqrt h)_p
 +\frac1h\int_0^{h/2}\norm{\widetilde\Delta_t^2f}{\lp}\,dt\\
 &\le\omega_2^\ph(f,\sqrt h)_p
 +\left(\frac1h\int_0^{h/2}
 \norm{\widetilde\Delta_t^2f}{\lp}^q\,dt\right)^{1/q}\\
 &\le\omega_2^\ph(f,\sqrt h)_p
 +\left(\frac1h\int_0^{h/2}
 \norm{\widetilde\Delta_t^2f}{\lp}^p\,dt\right)^{1/p}\\
 &\lesssim\inf_{g\in C^2[0,1]}
 \{\norm{f-g}{p}+\norm{f-g}{\lp}
 +h\norm{\ph^2g''}{p}\}\\
 &\asymp\norm{f-B_nf}{p}+\norm{f-B_nf}{\lp},
\end{align*}
which proves \eqref{semiq}, with constants independent of $q$.

To prove \eqref{interpcont}, first observe that, by \eqref{linstab}, \eqref{linest} and \eqref{sci}, we have
\begin{align*}
 \norm{I_nf-B_nf}{p}
 &\le\norm{I_n(f-B_nf)}{p}+\norm{I_nB_nf-B_nf}{p}\\
 &\lesssim\norm{f-B_nf}{\lp}+h\norm{\ph^2(B_nf)''}{p}\\
 &\lesssim\norm{f-B_nf}{\lp}.
\end{align*}
Hence, using the triangle inequality in both directions and \eqref{discrete}, we obtain
\begin{align*}
 \norm{f-B_nf}{p}+\norm{f-B_nf}{\lp}
 &\asymp\norm{f-I_nf}{p}+\norm{f-B_nf}{\lp}\\
 &\asymp\norm{f-I_nf}{p}+\omega_2^\ph(I_nf,\sqrt h)_p\\
 &\asymp\norm{f-I_nf}{p}+\omega_2^\ph(f,\sqrt h)_p.
\end{align*}
The last equivalence follows from \eqref{dtbounded} and subadditivity of $\omega_2^\ph$. This completes the proof.

\subsection{Proof of Theorem~\ref{comparison}}
For $n=1$, equivalence~\eqref{compareequiv} is immediate. Let $n\ge2$ and $0<\varepsilon\le1/2$. For $1\le k<n$, by the definition of the second difference, we have
\begin{align*}
 (f-B_nf)_k
 &=-\frac1{2\varepsilon h}\int_0^{\varepsilon h}(\Delta_t^2f)_k\,dt\\
 &\quad+\frac1{2\varepsilon h}\int_{kh-\varepsilon h}^{kh+\varepsilon h}(f-B_nf)(s)\,ds+\frac1{2\varepsilon h}\int_0^{\varepsilon h}(\Delta_t^2B_nf)_k\,dt.
\end{align*}
By \eqref{diffintegral} and \eqref{weightlocal},
for $0<t\le\varepsilon h$ we get
\[
 |(\Delta_t^2 B_nf)_k|
 \le4\varepsilon\int_{kh-\varepsilon h}^{kh+\varepsilon h}
 |\ph^2(s)(B_nf)''(s)|\,ds,
\]
since $t\le\varepsilon h\le2\varepsilon\ph_k^2
\le4\varepsilon\ph^2(s)$ for $|s-kh|\le t$.
Consequently,
\begin{align*}
 |(f-B_nf)_k|
 &\le\frac1{2\varepsilon h}\int_0^{\varepsilon h}|(\Delta_t^2f)_k|\,dt\\
 &\quad+\frac1{2\varepsilon h}\int_{kh-\varepsilon h}^{kh+\varepsilon h}|(f-B_nf)(s)|\,ds
 +2\varepsilon\int_{kh-\varepsilon h}^{kh+\varepsilon h}|\ph^2(s)(B_nf)''(s)|\,ds.
\end{align*}
By H\"older's inequality, the disjointness of the intervals $[kh-\varepsilon h,kh+\varepsilon h]$, and \eqref{endpoints}, we obtain
\begin{align*}
 \norm{f-B_nf}{\lp}^p
 &\lesssim\frac1{\varepsilon h(n+1)}\sum_{k=1}^{n-1}\int_0^{\varepsilon h}|(\Delta_t^2f)_k|^p\,dt\\
 &\qquad+\frac1{\varepsilon h(n+1)}\int_0^1|(f-B_nf)(s)|^p\,ds\\
 &\qquad+\frac{\varepsilon^p(2\varepsilon h)^{p-1}}{n+1}\int_0^1|\ph^2(s)(B_nf)''(s)|^p\,ds\\
 &\lesssim\varepsilon^{-1}\bigl(R_n(f)_p^p+\norm{f-B_nf}{p}^p\bigr)
 +\varepsilon^{2p-1}h^p\norm{\ph^2(B_nf)''}{p}^p.
\end{align*}
Taking the $p$th root and applying \eqref{sci}, we conclude that
\begin{align*}
 \norm{f-B_nf}{\lp}
 &\lesssim\varepsilon^{-1/p}\bigl(R_n(f)_p+\norm{f-B_nf}{p}\bigr)
 +\varepsilon^{2-1/p}\norm{f-B_nf}{\lp}.
\end{align*}
Choosing $\varepsilon$ sufficiently small
(depending only on $p$), we have
\begin{equation}\label{compare}
 \norm{f-B_nf}{\lp}
 \lesssim R_n(f)_p+\norm{f-B_nf}{p}.
\end{equation}
On the other hand, using \eqref{semiq} with $q=p$, we obtain
\[
 R_n(f)_p\lesssim\left(h^{-1}\int_0^{h/2}\norm{\widetilde\Delta_t^2f}{\lp}^p\,dt\right)^{1/p}
 \lesssim\norm{f-B_nf}{p}+\norm{f-B_nf}{\lp}.
\]
Combining this estimate with \eqref{compare},
we prove \eqref{compareequiv}.

\subsection{Proof of Corollary~\ref{ordinary}}
We use the following averaged modulus of smoothness
\[
 \tau_2(f,h)_p=\norm{\omega_2(f,\cdot,h)}{p},
\]
where
\[
 \omega_2(f,y,h):=\sup\bigl\{
 |\Delta_t^2f(x)|:\ t>0,\
 x\pm t\in[y-h,y+h]\cap[0,1]\bigr\}.
\]
It is well known, see, e.g.,~\cite[Lemma 3, p.~380]{Iv86},
that for $f\in C[0,1]$,
\begin{equation}\label{tau}
 \tau_2(f,h)_p\le Ch^{1/p}\int_0^h
 \frac{\omega_2(f,t)_p}{t^{1+1/p}}\,dt.
\end{equation}

We put $J_k=[kh-h/2,kh+h/2]$, $1\le k<n$.
Then, for $y\in J_k$ and $0<t\le h/2$, we have
\[
 |(\Delta_t^2f)_k|\le\omega_2(f,y,h).
\]
Hence, since $|J_k|=h$, we obtain
\begin{align*}
 R_n(f)_p^p
 &\le\frac1h\sum_{k=1}^{n-1}\int_0^{h/2}
 \int_{J_k}\omega_2(f,y,h)^p\,dy\,dt\le\frac12\tau_2(f,h)_p^p.
\end{align*}
Combining this estimate with \eqref{compareequiv}
and \eqref{tau} gives \eqref{ordinaryineq}.

To prove \eqref{weightedineq}, we apply the above argument
on each interval $J_k$ separately. Using \eqref{tau}
after an affine change of variables, we obtain
\[
 \left(\int_0^{h/2}|(\Delta_t^2f)_k|^p\,dt\right)^{1/p}
 \lesssim\tau_2(f,h)_{L_p(J_k)}
 \lesssim h^{1/p}\int_0^h
 \frac{\omega_2(f,u)_{L_p(J_k)}}{u^{1+1/p}}\,du,
\]
where both moduli of smoothness are taken on $J_k$.
Hence, by Minkowski's inequality, we have
\begin{equation}\label{localtau}
 R_n(f)_p\lesssim h^{1/p}\int_0^h
 \frac{\left(\sum_{k=1}^{n-1}
 \omega_2(f,u)_{L_p(J_k)}^p\right)^{1/p}}
 {u^{1+1/p}}\,du.
\end{equation}

For any $g\in C^2[0,1]$, using the subadditivity
of the modulus of smoothness and the standard estimate
$\omega_2(g,u)_{L_p(J_k)}\le u^2\norm{g''}{L_p(J_k)}$,
we obtain
\begin{align*}
 \left(\sum_{k=1}^{n-1}
 \omega_2(f,u)_{L_p(J_k)}^p\right)^{1/p}
 &\lesssim
 \left(\sum_{k=1}^{n-1}
 \norm{f-g}{L_p(J_k)}^p\right)^{1/p}+u^2\left(\sum_{k=1}^{n-1}
 \norm{g''}{L_p(J_k)}^p\right)^{1/p}\\
 &\lesssim\norm{f-g}{p}
 +\frac{u^2}{h}\norm{\ph^2g''}{p},
\end{align*}
where in the last inequality we used that
$\ph^2(x)\gtrsim h$ on $J_k$ and that the intervals
$J_k$ have disjoint interiors.
Taking the infimum over $g\in C^2[0,1]$ in the above
inequality and applying \eqref{dt}, we obtain
\[
 \left(\sum_{k=1}^{n-1}
 \omega_2(f,u)_{L_p(J_k)}^p\right)^{1/p}
 \lesssim\omega_2^\ph(f,u/\sqrt h)_p.
\]
Substituting this estimate into \eqref{localtau}, we obtain
\begin{equation}\label{weightedR}
 R_n(f)_p
 \lesssim h^{1/p}\int_0^h
 \frac{\omega_2^\ph(f,u/\sqrt h)_p}{u^{1+1/p}}\,du
 =h^{1/(2p)}\int_0^{\sqrt h}
 \frac{\omega_2^\ph(f,t)_p}{t^{1+1/p}}\,dt.
\end{equation}
Together with \eqref{compareequiv}, this gives
\eqref{weightedineq}.

\subsection{Proof of Theorem~\ref{multiscale}}

The case $n=1$ is immediate. Denote
$e_m=\norm{f-B_mf}p$, $d_m=\norm{f-B_mf}{\ell_p^m}$ and $\beta=1/(2p)$.
Fix $n\ge2$ and put
\[
 M=\sup_{j\ge0}(2^jn)^\alpha e_{2^jn}.
\]
We may assume that $M<\infty$.

Since $B_mf\to f$ uniformly, for $l=2^in$, $i\ge0$,
we have
\begin{equation}\label{telescopingineq}
 d_l
 =\norm{\sum_{j=0}^\infty
 (B_{2^{j+1}l}f-B_{2^jl}f)}{\ell_p^l}
 \le\sum_{j=0}^\infty
 \norm{B_{2^{j+1}l}f-B_{2^jl}f}{\ell_p^l}.
\end{equation}

In what follows, we use two auxiliary inequalities.
The first one follows from \eqref{localtraceineq}
with $n=l$ and $s=\varepsilon/\sqrt{lm}$,
where $m\ge l$ and $0<\varepsilon\le1/2$:
\begin{equation}\label{rescaledtraceineq}
 \norm g{\ell_p^{l,\circ}}
 \lesssim
 \left(\frac ml\right)^\beta
 \left(
 \varepsilon^{-1/p}\norm gp
 +\varepsilon^{r-1/p}m^{-r/2}
 \norm{\ph^rg^{(r)}}p
 \right).
\end{equation}
The second is the classical derivative estimate
(see \cite[Theorem~9.4.1, p.~125]{DT})
\begin{equation}\label{higherderiv}
 \norm{\ph^r(B_mf)^{(r)}}\infty
 \lesssim m^{r/2}\norm f\infty.
\end{equation}

We first establish a preliminary estimate for $d_l$
with a rate of decay slightly slower than $l^{-\alpha}$.
To this end, we choose an even positive integer $r$
sufficiently large so that
 $\gamma=\alpha\left(1-1/{(rp)}\right)>\beta.$

Let $m=2^jl$, $j\ge0$. Since $B_{2m}f-B_mf$
vanishes at the endpoints by \eqref{endpoints},
it follows from \eqref{rescaledtraceineq}
and \eqref{higherderiv} that
\begin{align*}
 \norm{B_{2m}f-B_mf}{\ell_p^l}
 &\lesssim
 \left(\frac ml\right)^\beta
 \left(
 \varepsilon^{-1/p}(e_m+e_{2m})
 +\varepsilon^{r-1/p}\norm f\infty
 \right)\\
 &\lesssim
 \left(\frac ml\right)^\beta
 \left(
 \varepsilon^{-1/p}Mm^{-\alpha}
 +\varepsilon^{r-1/p}\norm f\infty
 \right).
\end{align*}
With $\varepsilon=\frac12m^{-\alpha/r}$,
the above estimate becomes
\[
 \norm{B_{2m}f-B_mf}{\ell_p^l}
 \lesssim (M+\norm f\infty)
 2^{-j(\gamma-\beta)}l^{-\gamma}.
\]
Substituting this estimate  into \eqref{telescopingineq}
yields
\begin{align*}
 d_l
 &\lesssim
 (M+\norm f\infty)l^{-\gamma}
 \sum_{j=0}^\infty 2^{-j(\gamma-\beta)}
 \lesssim
 (M+\norm f\infty)l^{-\gamma}.
\end{align*}
In particular,
\[
 A:=\sup_{i\ge0}(2^in)^\gamma d_{2^in}<\infty.
\]

We now use the strong converse inequality \eqref{sci}
to improve the rate of decay from $l^{-\gamma}$
to $l^{-\alpha}$. To this end, we apply
\eqref{rescaledtraceineq} with $r=2$ and use
\eqref{sci} to estimate the weighted second derivatives.
For $m=2^jl$, this gives
\begin{align*}
 \norm{B_{2m}f-B_mf}{\ell_p^l}
 &\lesssim
 \left(\frac ml\right)^\beta
 \left(
 \varepsilon^{-1/p}(e_m+e_{2m})
 +\varepsilon^{2-1/p}(d_m+d_{2m})
 \right)\\
 &\lesssim
 \left(\frac ml\right)^\beta
 \left(
 \varepsilon^{-1/p}Mm^{-\alpha}
 +\varepsilon^{2-1/p}Am^{-\gamma}
 \right)\\
 &=\varepsilon^{-1/p}Ml^{-\alpha}
 2^{-j(\alpha-\beta)}
 +\varepsilon^{2-1/p}Al^{-\gamma}
 2^{-j(\gamma-\beta)}.
\end{align*}
Hence, by \eqref{telescopingineq}, we have
\begin{align*}
 d_l
 &\lesssim
 \varepsilon^{-1/p}Ml^{-\alpha}
 \sum_{j=0}^\infty 2^{-j(\alpha-\beta)}
 +\varepsilon^{2-1/p}Al^{-\gamma}
 \sum_{j=0}^\infty 2^{-j(\gamma-\beta)}\\
 &\lesssim
 \varepsilon^{-1/p}Ml^{-\alpha}
 +\varepsilon^{2-1/p}Al^{-\gamma}.
\end{align*}
Multiplying the above inequality by $l^\gamma$ and taking the supremum
over $l=2^in$, $i\ge0$, we arrive at
\[
 A\le C\varepsilon^{-1/p}Mn^{\gamma-\alpha}
 +C\varepsilon^{2-1/p}A,
\]
where $C$ depends only on $p$ and $\alpha$.
Since $A<\infty$, we can choose $\varepsilon>0$
sufficiently small so that
$C\varepsilon^{2-1/p}\le1/2$ and obtain
$A\lesssim Mn^{\gamma-\alpha}$.
Consequently,
\[
 d_n\le n^{-\gamma}A
 \lesssim Mn^{-\alpha}
 =\sup_{j\ge0}2^{j\alpha}e_{2^jn},
\]
which proves \eqref{multiscaleineq}.

\subsection{Proof of Corollary~\ref{rates}}

The equivalence of the first two conditions in
\eqref{ratechain} follows from \eqref{multiscaleineq}.
The second implies the third by \eqref{semi} and
monotonicity of the modulus. For $\alpha<1$, the third
condition is equivalent to $E_m(f)_p=O(m^{-2\alpha})$
by the classical direct and inverse theorems
\cite[Theorems~7.2.1 and 7.2.4, pp.~79, 83]{DT}.

It remains to show that the third condition implies
the second. By \eqref{forms}, it suffices to prove
that
\[
 \norm{f-A_hf}{\lp}=O(h^\alpha).
\]
Using \eqref{avgid}, H\"older's inequality, and
\eqref{weightedR}, we obtain
\begin{align*}
 \norm{f-A_hf}{\lpi}
 &\le R_n(f)_p
 \lesssim h^{1/(2p)}\int_0^{\sqrt h}
 \frac{\omega_2^\ph(f,t)_p}{t^{1+1/p}}\,dt\\
 &\lesssim h^{1/(2p)}\int_0^{\sqrt h}
 t^{2\alpha-1-1/p}\,dt
 \lesssim h^\alpha.
\end{align*}

We now estimate the error at the endpoints.
If $\alpha\le1/p$, then by the definition of $A_h$,
\[
 h^{1/p}|f(0)-(A_hf)_0|
 \lesssim h^{1/p}\sup_{0\le x\le h}|f(x)-f(0)|
 =o(h^\alpha).
\]
If $\alpha>1/p$, let $P_m$ be a polynomial of best
approximation to $f$ from $\mathcal P_m$, where
$m=\lfloor\sqrt n\rfloor$. Using the polynomial realization \eqref{polyreal},
we get
\begin{equation*}
 \norm{f-P_m}p+m^{-2}\norm{\ph^2P_m''}p
 =O(m^{-2\alpha}).
\end{equation*}
By the Ul'yanov-type inequality (see the proof of
Theorem~4.1 in \cite[p.~110]{DitzianTikhonov2005}), we obtain
\[
 h^{1/p}\norm{f-P_m}\infty
 \lesssim h^{1/p}\sum_{j=0}^\infty
 (2^jm)^{2/p}E_{2^jm}(f)_p
 =O(h^\alpha).
\]
Consequently, by \eqref{avgsmooth} and the definition
of $A_h$, we have
\begin{align*}
 h^{1/p}|f(0)-(A_hf)_0|
 &\lesssim h^{1/p}\norm{f-P_m}\infty
 +\norm{P_m-A_hP_m}{\lp}\\
 &\lesssim h^{1/p}\norm{f-P_m}\infty
 +h\norm{\ph^2P_m''}p
 =O(h^\alpha).
\end{align*}
The same estimates hold at the endpoint $x=1$.
Thus, combining the estimates at the interior nodes
and the endpoints, we obtain
$\norm{f-A_hf}{\lp}=O(h^\alpha)$, as required.

The assertions with $o$ follow from the same arguments
and the classical inverse inequality
\cite[Theorem~7.2.4]{DT}.

\subsection{Proof of Proposition~\ref{sharpness}}

Let $N$ be a sufficiently large prime and
$I_N=\{k\in\mathbb N:N/4\le k\le 3N/4\}$.
We choose $\eta\in C_c^\infty(-1,1)$ with
$0\le\eta\le1$ and $\eta(0)=1$ and put
\[
 \varepsilon_k=N^{-2p-1}2^{-k},\qquad
 u_k(x)=\eta\left(\frac{x-k/N}{\varepsilon_k}\right).
\]
We further define
\[
 F_N=\sum_{k\in I_N}(-1)^ku_k,\qquad
 G_N=\sum_{k\in I_N}u_k.
\]
Since the supports of $u_k$ are disjoint, we get
$\norm{F_N}\infty,\norm{G_N}\infty\le1$.
Moreover, by the definition of $u_k$, we have
\begin{equation}\label{bumpnorms}
 \norm{u_k}p\lesssim\varepsilon_k^{1/p},
 \qquad
 \norm{u_k''}p\lesssim\varepsilon_k^{1/p-2}.
\end{equation}
Thus, summing over $k\in I_N$, we deduce that
\begin{equation}\label{bumpLp}
 \norm{F_N}p+\norm{G_N}p
 \lesssim\sum_{k\in I_N}\varepsilon_k^{1/p}
 \lesssim N^{-2-1/p}.
\end{equation}

We first estimate the moduli of smoothness of $F_N$
and $G_N$. It follows from \eqref{dtbounded},
\eqref{dtsmooth}, and \eqref{bumpnorms} that
\begin{align}
 \omega_2^\ph(F_N,t)_p+\omega_2^\ph(G_N,t)_p
 &\lesssim \sum_{k\in I_N}\omega_2^\ph(u_k,t)_p
 \notag\lesssim \sum_{k\in I_N}
 \min\{\varepsilon_k^{1/p},t^2\varepsilon_k^{1/p-2}\}
 \notag\\
 &=\sum_{\varepsilon_k\le t}\varepsilon_k^{1/p}
 +t^2\sum_{\varepsilon_k>t}\varepsilon_k^{1/p-2}
 \lesssim t^{1/p}+t^2t^{1/p-2}
 \lesssim t^{1/p}.\label{uniformsmooth}
\end{align}

We next show that
\begin{equation}\label{uniformpure}
 \sup_{m\ge1}m^{1/(2p)}\norm{F_N-B_mF_N}p
 \lesssim1.
\end{equation}
We distinguish between two ranges of $m$. If $m\le N^{2p}$ and $j/m\ne k/N$, then
\[
 \left|\frac jm-\frac kN\right|
 =\frac{|jN-km|}{mN}
 \ge\frac1{mN}
 \ge N^{-2p-1}>\varepsilon_k.
\]
Consequently, a node $j/m$ can belong to the support
of $u_k$ only if $j/m=k/N$.
Since $N$ is prime and $1\le k<N$, this equality
is possible only when $m$ is a multiple of $N$.
Therefore, $B_mF_N=0$ if $N\nmid m$, whereas
for $m=qN$ we have
\[
 B_mF_N(x)=\sum_{k\in I_N}(-1)^kp_{m,qk}(x).
\]
By Lemma~\ref{basis}, for each fixed $x$, the sequence
$p_{m,qk}(x)$, $k\in I_N$, is unimodal.
Thus, splitting the alternating sum into two monotone
parts and using Stirling's formula
(see also \cite[(2.10)]{Iv86}), we obtain
\begin{equation}\label{alternating}
 \norm{B_mF_N}\infty
 \le 2\max_{k\in I_N}\norm{p_{m,qk}}\infty
 \lesssim
 \max_{k\in I_N}\sqrt{\frac{m}{qk(m-qk)}}
 \lesssim m^{-1/2},
\end{equation}
where the last inequality follows from
$qk/m=k/N\in[1/4,3/4]$.
Combining \eqref{alternating} with \eqref{bumpLp},
we get
\[
 m^{1/(2p)}\norm{F_N-B_mF_N}p
 \lesssim m^{1/(2p)}N^{-2-1/p}
 +m^{1/(2p)-1/2}
 \lesssim1.
\]

At the same time, if $m>N^{2p}$, then, taking into account
that ${\rm supp}\,u_k$ contains at most
$2m\varepsilon_k+1$ nodes of $X_m$, and using
\eqref{stabcont} and \eqref{bumpnorms}, we obtain
\begin{equation}\label{bumperror1}
\begin{aligned}
 \norm{u_k-B_mu_k}p
 &\le\norm{u_k}p+\norm{B_mu_k}p\\
 &\lesssim\varepsilon_k^{1/p}
 +(\varepsilon_k+m^{-1})^{1/p}
 \lesssim\varepsilon_k^{1/p}+m^{-1/p}.
\end{aligned}
\end{equation}
On the other hand, by \eqref{directcont} and \eqref{bumpnorms},
we get
\begin{equation}\label{bumperror2}
 \norm{u_k-B_mu_k}p
 \lesssim m^{-1}\norm{\ph^2u_k''}p
 \lesssim m^{-1}\varepsilon_k^{1/p-2}.
\end{equation}
Thus, combining \eqref{bumperror1} and \eqref{bumperror2},
we obtain
\begin{equation}\label{bumperror3}
 \norm{u_k-B_mu_k}p
 \lesssim\min\{\varepsilon_k^{1/p},
               m^{-1}\varepsilon_k^{1/p-2}\}
          +m^{-1/p}.
\end{equation}
Further, summing \eqref{bumperror3} over $k\in I_N$
and estimating the sum of the minima as in
\eqref{uniformsmooth} with $t=m^{-1/2}$, we get
\begin{align*}
 \norm{F_N-B_mF_N}p
 &\le\sum_{k\in I_N}\norm{u_k-B_mu_k}p\\
 &\lesssim m^{-1/(2p)}+Nm^{-1/p}
 \lesssim m^{-1/(2p)}.
\end{align*}
This completes the proof of \eqref{uniformpure}.

We now establish lower bounds for the discrete
approximation error of $F_N$ and the integral
approximation error of $G_N$.
At the nodes $k/N$, $k\in I_N$, we have
$F_N(k/N)=(-1)^k$ and $G_N(k/N)=1$,
while both functions vanish at the other nodes.
Hence, by \eqref{alternating}, we have
\[
 \norm{F_N-B_NF_N}{\ell_p^N}
 \ge
 \left(\frac{\#I_N}{N+1}\right)^{1/p}
 -CN^{-1/2}\gtrsim1.
\]
Similarly, by positivity of $B_N$ and~\eqref{betamom}, we obtain
\[
 \norm{B_NG_N}p\ge\norm{B_NG_N}1
 =\frac{\#I_N}{N+1}\gtrsim1.
\]
Since $\norm{G_N}p\to0$ by \eqref{bumpLp},
we conclude that, for sufficiently large $N$,
\begin{equation}\label{bumplower}
 \norm{F_N-B_NF_N}{\ell_p^N}\gtrsim1,
 \qquad
 \norm{G_N-B_NG_N}p\gtrsim1.
\end{equation}

It remains to pass from the sequences of smooth
functions $F_N$ and $G_N$ to individual continuous
functions satisfying the required little-$o$
conditions.

Let $X$ be the space of continuous functions satisfying
\[
 \norm{f-B_mf}p=o(m^{-1/(2p)}),\qquad
 \omega_2^\ph(f,t)_p=o(t^{1/p}),
\]
equipped with the norm
\[
 \norm fX=\norm f\infty+
 \sup_{m\ge1}m^{1/(2p)}\norm{f-B_mf}p+
 \sup_{0<t\le1}t^{-1/p}\omega_2^\ph(f,t)_p.
\]
Let $Y$ be the corresponding space obtained by
omitting the approximation condition and the
second term in the norm.
The spaces $X$ and $Y$ are Banach spaces.
Indeed, every Cauchy sequence in either space
converges uniformly to a continuous function,
and it is readily seen that the convergence also
holds in the corresponding norm and that the limit
satisfies the defining little-$o$ conditions.
Moreover, by \eqref{directcont} and \eqref{dtsmooth},
we have $C^2[0,1]\subset X\subset Y$.

By \eqref{uniformsmooth} and \eqref{uniformpure},
we get
\begin{equation}\label{XYbounded}
 \norm{F_N}X+\norm{G_N}Y\lesssim1.
\end{equation}

To prove (i), we consider the bounded linear operators
\[
 T_n:X\to\ell_p^n,\qquad
 T_nf=\log(n+1)
 \bigl(f(j/n)-B_nf(j/n)\bigr)_{j=0}^n.
\]
If $\sup_{n\ge1}\norm{T_nf}{\ell_p^n}<\infty$ for every
$f\in X$, then, by the uniform boundedness principle,
\[
 \log(n+1)\norm{f-B_nf}{\lp}\le C\norm fX,
 \qquad f\in X,\quad n\ge1.
\]
Taking $f=F_N$ and $n=N$ and using \eqref{XYbounded},
we get
\[
 \log(N+1)\norm{F_N-B_NF_N}{\ell_p^N}
 \lesssim1,
\]
which contradicts \eqref{bumplower}.
Consequently, there exists $f\in X$ such that
\[
 \limsup_{n\to\infty}\log(n+1)
 \norm{f-B_nf}{\lp}=\infty.
\]
Since $\log(n+1)=o(n^\alpha)$ for every $\alpha>0$,
we obtain \eqref{sharpness1}.

Part (ii) is proved analogously by applying the
uniform boundedness principle to the operators
$f\mapsto\log(n+1)(f-B_nf)$ from $Y$ to $L_p[0,1]$
and using \eqref{XYbounded} and \eqref{bumplower}
for the functions $G_N$.

\subsection{Proof of Theorem~\ref{saturation}}

(i) $\Rightarrow$ (ii).
This follows from Corollary~\ref{rates} with $p=\alpha=1$.

(ii) $\Rightarrow$ (iii).
By \cite[Theorem~4.2.1(c)]{DT}, we have
$f\in AC_{\rm loc}(0,1)$, $f'\in BV_{\rm loc}(0,1)$,
and
\[
 \int_0^1\ph^2(x)\,d|f'|(x)<\infty.
\]
Choosing a right-continuous representative of $f'$
and using Tonelli's theorem and \eqref{weightdist}
(see also \cite[(2.1)]{Iv86}), we obtain
\begin{align*}
 \norm{f'-f'(1/2)}1
 &\le\int_0^1\min\{u,1-u\}\,d|f'|(u)\le2\int_0^1\ph^2(u)\,d|f'|(u)<\infty.
\end{align*}
Hence $f'\in L_1[0,1]$, which, together with
$f\in C[0,1]\cap AC_{\rm loc}(0,1)$, implies that
$f\in AC[0,1]$.
Moreover, using the identity
$
 d(\ph^2f')=\ph^2\,df'+(1-2x)f'(x)\,dx,
$
we obtain
\begin{align*}
 \operatorname{Var}_{(0,1)}(\ph^2f')
 \le\int_0^1\ph^2(x)\,d|f'|(x)
 +\norm{f'}1<\infty.
\end{align*}
Thus, $\ph^2f'\in BV[0,1]$.

(iii) $\Rightarrow$ (i).
This implication is known (see \cite[p.~379]{Iv86}).

Finally, if $\norm{f-B_nf}{1}=o(n^{-1})$,
then by Corollary~\ref{rates} with $p=\alpha=1$,
we have $\omega_2^\ph(f,t)_1=o(t^2)$.
Hence, $f\in\mathcal P_1$ by
\cite[Theorem~4.2.1(a)]{DT}.
The converse follows from the fact that $B_n$
reproduces linear polynomials.

\appendix
\section{Classical identities and estimates}
\subsection{Properties of the weight and of Bernstein polynomials}
\begin{lemma}\label{weight}
For $x\in[0,1]$,
\begin{equation}\label{weightdist}
 \tfrac12\min(x,1-x)\le\ph^2(x)\le\min(x,1-x).
\end{equation}
If $r>0$ and $[x-r,x+r]\subset[0,1]$, then
\begin{equation}\label{tentweight}
 \ph^2(x)(r-|u|)\le r\ph^2(x+u),\qquad |u|\le r.
\end{equation}
In particular,
\begin{equation}\label{weightlocal}
 \ph^2(x+u)\ge\tfrac12\ph^2(x),\qquad |u|\le r/2.
\end{equation}
\end{lemma}
\begin{proof}
Inequality \eqref{weightdist} is immediate. For $0\le u\le r$, by the concavity and nonnegativity of $\ph^2$,
\[
 \ph^2(x+u)\ge(1-u/r)\ph^2(x)+(u/r)\ph^2(x+r)
 \ge(1-u/r)\ph^2(x).
\]
The case $u\le0$ is analogous. Formula \eqref{weightlocal} follows from \eqref{tentweight}.
\end{proof}

We recall the following standard identities for Bernstein polynomials (see DeVore and Lorentz \cite[Chapter 10, Sections 1--2, pp.~303--306]{DL}):
\begin{equation}\label{partition}
 \sum_{k=0}^np_{n,k}(x)=1,
\end{equation}
\begin{equation}\label{reflection}
 p_{n,k}(x)=p_{n,n-k}(1-x),
\end{equation}
\begin{equation}\label{recurrence}
 p_{n,k}(x)=(1-x)p_{n-1,k}(x)+xp_{n-1,k-1}(x),
\end{equation}
\begin{equation}\label{basisder}
 p_{n,k}'(x)=n(p_{n-1,k-1}(x)-p_{n-1,k}(x)).
\end{equation}
The operators $B_n$ reproduce affine functions:
\begin{equation}\label{affine}
 B_ng=g,\qquad g\in\mathcal P_1.
\end{equation}
For $f(x)=x^2$,
\begin{equation}\label{quadratic}
 B_nf(x)=x^2+\frac{\ph^2(x)}n.
\end{equation}
In addition,
\begin{equation}\label{endpoints}
 B_nf(0)=f_0,\qquad B_nf(1)=f_n.
\end{equation}
We also recall the classical derivative formulas
\cite[(2.3), p.~306]{DL}:
\begin{equation}\label{firstder}
 (B_nf)'(x)=n\sum_{k=0}^{n-1}(f_{k+1}-f_k)p_{n-1,k}(x),
\end{equation}
\begin{equation}\label{secondder}
 (B_nf)''(x)=n(n-1)\sum_{k=1}^{n-1}(\Delta_{1/n}^2 f)_kp_{n-2,k-1}(x).
\end{equation}
We use the identity
\begin{equation}\label{basismult}
 n(n-1)\ph^2(x)p_{n-2,k-1}(x)=k(n-k)p_{n,k}(x),\quad 1\le k<n,
\end{equation}
so that \eqref{secondder} gives
\begin{equation}\label{deriv}
 \ph^2(B_nf)''=n^2 B_n(\ph^2\Delta_{1/n}^2f).
\end{equation}
For $n=1$ the expressions in \eqref{deriv} vanish.

\begin{lemma}\label{basis}
For $0\le k\le n$ and $r=0,1,\ldots$,
\begin{equation}\label{betamom}
 (n+1)\int_0^1t^rp_{n,k}(t)\,dt=\frac{(k+r)!(n+1)!}{k!(n+r+1)!}.
\end{equation}
The function $p_{n,k}$ is nondecreasing on $[0,k/n]$
and nonincreasing on $[k/n,1]$.
Moreover, for each fixed $x\in[0,1]$, the sequence
$\{p_{n,k}(x)\}_{k=0}^n$ is unimodal.
For $1\le k<n$,
\begin{equation}\label{tailleft}
 \sum_{l=k}^{n-1}p_{n-1,l}(x)=(n-1)\int_0^xp_{n-2,k-1}(t)\,dt,
\end{equation}
\begin{equation}\label{tailright}
 \sum_{l=0}^{k-1}p_{n-1,l}(x)=(n-1)\int_x^1p_{n-2,k-1}(t)\,dt,
\end{equation}
\begin{equation}\label{centralmoment}
 (n-1)\int_0^1(nt-k)^2p_{n-2,k-1}(t)\,dt=\frac{n^2\ph_k^2}{n+1},
\end{equation}
\begin{equation}\label{absmoment}
 (n-1)\int_0^1|nt-k|p_{n-2,k-1}(t)\,dt=2n\ph_k^2p_{n,k}(k/n).
\end{equation}
\end{lemma}
\begin{proof}
Formula \eqref{betamom} is the beta integral.
Monotonicity with respect to $x$ follows from
\[
 \ph^2(x)p_{n,k}'(x)=(k-nx)p_{n,k}(x).
\]
The unimodality with respect to $k$ follows from
the observation that, for $x\in(0,1)$ and $0\le k<n$,
\[
 \frac{p_{n,k+1}(x)}{p_{n,k}(x)}
 =\frac{(n-k)x}{(k+1)(1-x)}\ge1
 \quad\Longleftrightarrow\quad
 k+1\le(n+1)x.
\]
The identities \eqref{tailleft} and \eqref{tailright}
follow from \eqref{basisder} by telescoping. Formula \eqref{centralmoment} is a consequence of \eqref{betamom} for $r=0,1,2$. Finally,
\[
 (\ph^2(t)p_{n-2,k-1}(t))'=(k-nt)p_{n-2,k-1}(t).
\]
Integration over $[0,k/n]$ and $[k/n,1]$ gives
\begin{align*}
 &(n-1)\int_0^1|nt-k|p_{n-2,k-1}(t)\,dt\\
 &\qquad=2(n-1)\ph_k^2p_{n-2,k-1}(k/n)=2n\ph_k^2p_{n,k}(k/n),
\end{align*}
where the last equality follows from \eqref{basismult}.
\end{proof}

\subsection{Properties of the Ditzian--Totik modulus of smoothness}

We use the classical $K$-functional characterization
of the Ditzian--Totik modulus of smoothness
(see \cite[Theorem~2.7]{KLS} and
\cite[Section~3, p.~110]{Ditzian2007}):
\begin{equation}\label{dt}
 \omega_2^\ph(f,t)_p\asymp
 \inf_{g\in C^2[0,1]}
 \left\{\norm{f-g}{p}+t^2\norm{\ph^2g''}{p}\right\},
 \qquad 0<t\le1.
\end{equation}
In particular, we have
\begin{equation}\label{dtbounded}
 \omega_2^\ph(f,t)_p\le C\norm f p
\end{equation}
and
\begin{equation}\label{dtsmooth}
 \omega_2^\ph(g,t)_p\le Ct^2\norm{\ph^2g''}{p},
 \qquad g\in C^2[0,1].
\end{equation}

We also use the polynomial realization of the
Ditzian--Totik modulus
(see \cite[Section~5, pp.~113--114]{Ditzian2007}):
\begin{equation}\label{polyreal}
 \omega_2^\ph(f,1/m)_p\asymp
 \norm{f-P_m}{p}+m^{-2}\norm{\ph^2P_m''}{p},
\end{equation}
where $P_m$ is a polynomial of best approximation
to $f$ from $\mathcal P_m$ and $m\ge3$.

\section*{Acknowledgments}

The author would like to thank K.~G.~Ivanov
for interesting discussions and for drawing
the author's attention to the problem of approximation
by Bernstein polynomials in $L_p$.

\end{document}